\documentclass[11pt]{amsart}

\usepackage{amsmath,amssymb,amsthm,tikz}
\usetikzlibrary{patterns}
\usetikzlibrary{arrows.meta}
\usetikzlibrary{decorations.pathreplacing}

\usepackage[numbers,comma,square,sort&compress]{natbib}
\usepackage{mathabx}   
\usepackage{datetime}
\usdate
\usepackage[normalem]{ulem}  
\RequirePackage{color}
\RequirePackage[colorlinks,urlcolor=my-blue,linkcolor=my-red,citecolor=my-green]{hyperref}
\usepackage{soul}

\numberwithin{figure}{section}

 \usepackage{enumitem}    

\usepackage{scalerel}    
\usepackage{stmaryrd}   
\usepackage{mathabx}   
\usetikzlibrary{shapes.misc}     
\usetikzlibrary{calc}

\usepackage{rotating,centernot,cancel}    

\usepackage{comment}

\definecolor{my-blue}{rgb}{0.0,0.0,0.6}
\definecolor{my-red}{rgb}{0.5,0.0,0.0}
\definecolor{my-green}{rgb}{0.0,0.5,0.0}
\definecolor{nicos-red}{rgb}{0.75,0.0,0.0}

\newtheorem{theorem}{\sc Theorem}[section]
\newtheorem{lemma}[theorem]{\sc Lemma}
\newtheorem{proposition}[theorem]{\sc Proposition}
\newtheorem{corollary}[theorem]{\sc Corollary}

\numberwithin{equation}{section}
\theoremstyle{remark}
\newtheorem{remark}[theorem]{Remark}
\AtBeginEnvironment{remark}{%
  \pushQED{\qed}%
}
\AtEndEnvironment{remark}{\popQED\endremark}

\newcommand{\be}{\begin{equation}}
\newcommand{\ee}{\end{equation}}
\newcommand{\beq}{\begin{equation}}
\newcommand{\eeq}{\end{equation}}

\providecommand{\abs}[1]{\vert#1\vert}

\makeatletter
\newcommand{\oset}[3][0ex]{%
	\mathrel{\mathop{#3}\limits^{
			\vbox to#1{\kern-1\ex@
				\hbox{$\scriptstyle#2$}\vss}}}}
\makeatother

\newcommand{\bbZ}{\mathbb{Z}}

\def\cC{\mathcal{C}}  

\def\cG{\mathcal{G}}

\def\kS{\mathfrak{S}}

\def\bE{\mathbb{E}} 
\def\bN{\mathbb{N}}
\def\bP{\mathbb{P}}

\def\bR{\mathbb{R}}
\def\bZ{\mathbb{Z}}

 \def\Z{\bZ}  \def\R{\bR}\def\N{\bN}

\def\w{\omega}

\def\e{\varepsilon}

\def\m1{\mathbf{1}}

\def\E{\bE}
\def\P{\bP} 

\def\funct lp{L} 
\def\funct lpbar{\bar L} 

\def\Uset{\mathcal U}

\def\b{{b}}

\DeclareMathOperator{\ri}{ri}    

\definecolor{darkgreen}{rgb}{0.0,0.5,0.0}
\definecolor{darkblue}{rgb}{0.0,0.0,0.3}
\definecolor{nicosred}{rgb}{0.65,0.1,0.1}
\definecolor{light-gray}{gray}{0.7}
\allowdisplaybreaks[1]

\usepackage{filemod}

\def\cif1{v}   

\newcommand\bbullet{{\raisebox{0.5pt}{\scaleobj{0.6}{\bullet}}}} 

\def\tsp{\hspace{0.5pt}}  
\def\tspa{\hspace{0.7pt}}

\newcommand{\sig}{{\scaleobj{0.8}{\boxempty}}} 
\newcommand{\sigg}{{\scaleobj{0.9}{\boxempty}}} 

\def\timonote#1{{\color{darkgreen}{(T: #1)}}}
\soulregister\timonote{1}

\def\firasnote#1{{\color{orange}{(F: #1)}}}
\soulregister\firasnote{1}
\def\chrisnote#1{{\color{purple}{(C: #1)}}}
\soulregister\chrisnote{1}

\newif\ifshowgists   

\newif\ifshownotes   

\def\level{\bbL}     

\def\pawgt{W}  

\def\path{x_\bbullet}   
 
\def\Busgeo{A} 

\makeatletter
\newcommand*{\Xivert}{\mathord{\mathpalette\Xivert@\relax}}
\newcommand*{\Xivert@}[2]{%
  \setbox\z@\hbox{$\m@th#1\Xi$}%
  \ooalign{\copy\z@\cr
    \hidewidth\vrule\@width.075\ht\z@\@height.996\ht\z@\@depth-.002\ht\z@\hidewidth\cr}}
\makeatother
\def\jumps{\Xivert}              

\def\cif{\varphi}

\def\Geo{\cG}

\newcommand{\Lpp}{L}
\newcommand\cgeod{\phi}

\def\ed{e_{\mathrm{d}}}
\def\level{\ell}                

\def\Uz{\Uset^0}                
\DeclareFontFamily{U}{dutchcal}{\skewchar\font=45}
\DeclareFontShape{U}{dutchcal}{b}{n}{<-> dutchcal-b}{}
\DeclareFontFamily{U}{BOONDOX-cal}{\skewchar\font=45}
\DeclareFontShape{U}{BOONDOX-cal}{b}{n}{<-> BOONDOX-b-cal}{}
\DeclareMathAlphabet{\mathtiltfont}{U}{dutchcal}{b}{n}
\def\tilt{h}                   
\newcommand{\tiltof}[1]{\mathtiltfont{h}({#1})}   
\def\Ebd{\mathcal E}            
\allowdisplaybreaks[1]

\showgistsfalse 

\shownotesfalse 

\author[C.~Janjigian]{Christopher Janjigian}
\address{Christopher Janjigian\\ Purdue University\\  Department of Mathematics \\ 150 N University St\\ West Lafayette, IN 47901\\ USA.}
\email{cjanjigi@purdue.edu}
\urladdr{http://www.math.purdue.edu/~cjanjigi}
\thanks{C.~Janjigian was partially supported by Simons Foundation grant MPS-TSM-00012155. This work was also supported in part by a grant of access to OpenAI models through the ChatGPT for Academic Researchers program and by Anthropic through the Claude for Scientists program.}

\author[F.~Rassoul-Agha]{Firas Rassoul-Agha}
\address{Firas Rassoul-Agha\\ University of Utah\\  Department of Mathematics\\ 155S 1400E\\   Salt Lake City, UT 84112\\ USA.}
\email{firas@math.utah.edu}
\urladdr{http://www.math.utah.edu/~firas}
\thanks{F.\ Rassoul-Agha was partially supported by National Science Foundation grants DMS-2054630 and DMS-2450951 and Simons Foundation grant MPS-TSM-00013661. This work was also supported in part by a grant of access to Anthropic and OpenAI models through the Claude for Scientists and the ChatGPT EDU programs.}

\author[T.~Sepp\"al\"ainen]{Timo Sepp\"al\"ainen}
\address{Timo Sepp\"al\"ainen\\ University of Wisconsin--Madison\\  Department of Mathematics\\ 480 Lincoln Drive \\  Madison, WI 53706\\ USA.}
\email{seppalai@math.wisc.edu}
\urladdr{http://www.math.wisc.edu/~seppalai}
\thanks{T.~Sepp\"al\"ainen was partially supported by National Science Foundation grants  DMS-1854619, DMS-2152362, and DMS-2448375, by Simons Foundation grant 1019133, by the Wisconsin Alumni Research Foundation, and by a grant from ChatGPT for Academic Researchers.}


\begin{document}

\title[CGM geodesics in a common direction] {Geodesics with a common direction \\
in the planar corner growth model}

\makeatletter
\renewcommand{\datename}{}
\makeatother

\date{Last updated: December 8, 2026} 

\begin{abstract}  We show that in the planar corner growth model in an i.i.d.\ environment with a continuous marginal distribution, under mild moment assumptions, out of every lattice point and into each face of the limit shape there are one or two semi-infinite geodesics. Our result follows from a general structure theorem, also valid for weights with atoms, showing that every semi-infinite geodesic is generated by  one of the two extreme Busemann functions of its face. 
This project was developed with the help of generative AI and has been formalized in Lean. 
\end{abstract}

\maketitle

\setcounter{tocdepth}{1}
\tableofcontents

\section{Introduction}
\subsection{Corner growth model}
The \textit{corner growth model} (CGM), or \textit{directed last-passage percolation} (LPP), is one of the best-studied planar models of random growth in the 1+1 dimensional Kardar--Parisi--Zhang universality class. It can be thought of as a directed version of the well-known model of first-passage percolation, which is a canonical model of a random pseudo-metric on the square lattice.

In the CGM, random weights are assigned to the vertices of the lattice. The last-passage time between two ordered points is the maximal sum of the weights that can be collected along up-right paths connecting those points. This means that the admissible steps of each path are given by the coordinate basis vectors $e_1$ and $e_2$. By way of analogy to the metric case of first-passage percolation, we call the maximizing paths geodesics. Semi-infinite up-right paths are known as semi-infinite geodesics (or geodesic rays) if every finite subpath is a geodesic between its two endpoints.

\subsection{Semi-infinite geodesic uniqueness and non-uniqueness}
The program of understanding the large-scale geometry of semi-infinite geodesics in random growth models of this type began with the seminal work of Newman in \cite{New-95}. The early work in this area, e.g., \cite{How-New-97, Cat-Pim-11, Cat-Pim-12, Geo-Ras-Sep-17-ptrf-2}, largely focused on the typical behavior of infinite geodesics. Results of the type in these papers show that under some hypotheses on the limit shape, if one fixes an asymptotic direction, then there exists at most one semi-infinite geodesic with that asymptotic direction from each site of the lattice. An argument due to Licea and Newman \cite{Lic-New-96}, which adapts the argument of Burton and Keane \cite{Bur-Kea-89} to this setting, shows that all of these geodesics coalesce.

If the i.i.d.\ weights have a 
continuous marginal distribution,  the   finite geodesics   rooted at a point form a tree. This tree splits into two subtrees according to whether the first step goes up or to the right. The two subtrees are separated by a path on the dual lattice, known as the competition interface, which has a random asymptotic direction \cite{Fer-Pim-05, Geo-Ras-Sep-14}. Moreover, both subtrees contain a geodesic from that same root into the  asymptotic direction of the competition interface. Therefore, we know that atypical directions exist.

\subsection{Global description of semi-infinite geodesics}
In \cite{Jan-Ras-Sep-23}, the present authors gave the first complete characterization of the uniqueness and coalescence structure of the full family of semi-infinite geodesics for the model with i.i.d.\ weights and a continuous marginal distribution.  This characterization was conditional on hypotheses which could only be verified in the exactly solvable case of i.i.d.\ exponential weights. The present work is part of a larger project whose goal is to extend the main results of \cite{Jan-Ras-Sep-23} unconditionally beyond the setting of exactly solvable models and to weights which are not necessarily continuous.

The three inputs to the characterization of \cite{Jan-Ras-Sep-23} are (i) shape regularity, (ii) the \textit{no three geodesics} property, and (iii) the \textit{jump condition} of the Busemann process introduced in that paper. We explain the last two in more detail momentarily. All three problems had been open in general weight models until quite recently.

The \textit{no three geodesics} property means that from any site of the lattice, there are at most two semi-infinite geodesics with a subsequential limit point contained in any particular face. This property was originally proven in the exactly solvable exponential model by Coupier \cite{Cou-11} using inputs from TASEP \cite{Cou-Hei-12, Ami-Ang-Val-11}. Most solvable random growth models lack couplings to solvable particle systems like the one in \cite{Ami-Ang-Val-11}, so this argument proved difficult to generalize even to other exactly solvable settings. Busani recently introduced an alternative argument based on the scaling behavior of KPZ class models which, at a technical level, required some further detailed structure coming from exact solvability \cite{Bus-25-}. This approach has thus far only been implemented in the directed landscape, which is the universal scaling limit of the KPZ class, but it seems plausible that it may generalize to other solvable models with sufficient effort. The present paper presents a much simpler argument for the no three geodesics property, valid for non-solvable models.

The remaining input to the complete characterization of semi-infinite geodesics in \cite{Jan-Ras-Sep-23} is the ``jump condition,'' which remains open in non-solvable settings and which the methods of this paper shed no light on. Resolving this is work-in-progress.

\subsection{Regularity properties of the shape function resolved}
In October 2026, OpenAI released proofs of strict convexity and differentiability of the limit shape in first-passage percolation \cite{Ope-26-convdiff}, which were subsequently improved in \cite{Arm-Bou-26-}. Using generative AI tools, we ported the OpenAI proof of differentiability to LPP in \cite{Jan-Ras-Sep-26-diff-}. The strict concavity proof can also be adapted to LPP, but is not needed for the present work. This is planned future work in \cite{Ras-Sep-26-concave-}. Under differentiability of the limit shape, any semi-infinite geodesic must have all subsequential limit directions contained in a single face of the limit shape. Strict concavity would say that all of these faces are singletons and so the limiting direction actually exists.

\subsection{Busemann functions}
Our methods build on an approach to studying the structure of infinite geodesics which originates in the area of random growth in the works of Newman \cite{New-95} and especially Hoffman \cite{Hof-05, Hof-08}. This approach borrows an idea originally introduced in metric geometry in \cite{Bus-55} to describe the geometry of infinite geodesics through the behavior of Busemann functions, which, in this setting, can be thought of as limits of differences of passage times where a common terminal point is taken to infinity in some direction. In planar LPP, these functions are monotone as a function of the direction parameter in an appropriate sense. Therefore, viewed as a function of the direction parameter $\xi$, the Busemann functions define a stochastic process of random fields $\{B^{\xi\sigg}(x,y):\xi\in\,]e_2, e_1[\,,\,\sigg\in\{-,+\}, x,y\in\bbZ^2\}$. This is the \textit{Busemann process}. Connecting analytic properties of this random field to geometric properties of geodesics was one of the central ideas in \cite{Jan-Ras-Sep-23}. The jump condition mentioned above is the conjecture that the monotone function $\xi \mapsto B^{\xi+}(0,e_1)$ changes its values only at isolated jump discontinuities. This was verified in the exponential model with an exact computation by Fan and the third author \cite{Fan-Sep-20}.

\subsection{Main results of the present paper}
We assume that the weights are i.i.d.\ and nondegenerate, with a moment of order greater than $2$ on the negative part and greater than $4$ on the positive part. These moment hypotheses are chosen to be able to apply the differentiability of the limit shape previously shown in \cite{Jan-Ras-Sep-26-diff-}. 

For each $\xi$, each of the fields $B^{\xi+}$ and $B^{\xi-}$ defines semi-infinite geodesics from each site of the lattice. Because the limit shape is differentiable, these geodesics are known to be extremal in the sense that any semi-infinite geodesic with a subsequential limit in the same face of the limit shape as $\xi$ is bracketed by the rightmost $B^{\xi+}$ geodesic and the leftmost $B^{\xi-}$ geodesic. Our main results are the following: 
\begin{itemize}\itemsep=2pt
\item \emph{All geodesics are Busemann geodesics} (Theorem~\ref{thm:main}). Almost surely, simultaneously for every direction $\xi$, every semi-infinite geodesic with a subsequential limit in the same face of the limit shape as $\xi$ follows the minimal increments of $B^{\xi-}$ or the minimal increments of $B^{\xi+}$.
\item \emph{No three geodesics} (Theorem~\ref{thm:two} and Corollary~\ref{cor:dir}). Assume that the weights have a continuous marginal distribution. Then, almost surely, there are at most two semi-infinite geodesics rooted at any point of the lattice with subsequential limit points contained in any face of the limit shape.
\end{itemize}
The proof of the first result combines simple geometric arguments with the ergodic theorem. It extends to ergodic weights with appropriate moment assumptions. Without full differentiability, the result holds simultaneously for all directions whose (possibly degenerate) face stays away from the axes and has endpoints at which the limit shape is differentiable. 
In the interest of readability, the present paper focuses on the i.i.d.\ case, where differentiability is now known in the entire open first quadrant. The no three geodesics result combines the fact that all semi-infinite geodesics are Busemann geodesics with an analysis of the ties of the Busemann functions, and uses the independence and continuity of the weights.

\subsection{AI Acknowledgments}\label{sec:written}
This paper was written with the help of the generative AI systems ChatGPT and Claude. For many years we have worked on a collection of open problems for lattice growth models with general weights. One of these problems has been the  extension  to general weights  of the no-three-geodesics theorem proved by Coupier \cite{Cou-11}   for exponential weights. Our goal had always been to find the right way to apply the ergodic theorem to rule out a third geodesic. 

We gave extensive notes on our previous approaches to this and related problems to OpenAI's Astra~6.2, to see whether it could complete arguments we had pursued. In a discussion of these approaches, Astra suggested the approach presented here. Its key new idea was to introduce a shift-covariant lattice version of the Jacobian determinant which detects a third geodesic at a jump direction of the Busemann process. This discrete Jacobian determinant is built from Busemann functions and from a geodesic selected from a countable dense family of semi-infinite geodesics built from what we call \textit{extendable} geodesics. 

The differentiability of the shape function also plays a key role in the ergodic averaging argument, because it allows squeezing arguments with Busemann functions. OpenAI proved differentiability for first-passage percolation with exponential weights \cite{Ope-26-convdiff}.  We subsequently used generative AI tools to port that proof to last-passage percolation with general weights \cite{Jan-Ras-Sep-26-diff-}.

For weights without atoms, the countable family of semi-infinite geodesics in the proof can be replaced by the right-isolated geodesics studied in our earlier work \cite{Jan-Ras-Sep-26}, the last-passage analogue of the ccw-isolated geodesics of Ahlberg and Hoffman \cite{Ahl-Hof-16-}. Their ideas strongly influenced our prior efforts on this problem, which several of the notes that we gave to Astra developed. 

Anthropic's Claude Fable~5.2 produced a revised draft, which  the authors subsequently rewrote, using Claude to help copy edit the revisions. 

The results of this paper have been formalized in Lean~4 as part of a larger repository that contains results about directed last-passage percolation, available here:
\begin{center}
\url{https://github.com/cjanjigi/LPP}
\end{center}
The formalization was produced with a modified version of Scott Armstrong's Lean AutoFormalization skills, available at
\url{https://github.com/scottnarmstrong/LeanAutoformalizationSkills}

\subsection{Organization of the paper}
Section~\ref{sec:setting} describes the setting. Section~\ref{sec:inputs} collects the results of earlier works that we use, with their proofs in Appendix~\ref{app:inputs}. Section~\ref{sec:results} states the results. Section~\ref{sec:circ} contains the deterministic part of the main argument, a discrete Green's theorem and its consequence for geodesics. Section~\ref{sec:pf-main} proves Theorem~\ref{thm:main}. Section~\ref{sec:pf-two} proves Theorem~\ref{thm:two} and Corollary~\ref{cor:dir}.

\subsection{Notation and conventions}
$\Z_{\ge0}=\{0,1,2,\dotsc\}$ and $\N=\{1,2,3,\dotsc\}$. The open and closed first quadrants of the plane are $\R^2_{>0}=(0,\infty)^2$ and $\R^2_{\ge0}=[0,\infty)^2$. On $\R^2$ we use the norm $\abs z_1=\abs{z_1}+\abs{z_2}$ and the coordinatewise order: $u\le v$ if $u_1\le v_1$ and $u_2\le v_2$. Special vectors are $e_1=(1,0)$, $e_2=(0,1)$, and $\ed=(1,1)$. 
For real $a$ and $b$, $a\vee b=\max\{a,b\}$ and $a\wedge b=\min\{a,b\}$, and $t^+=t\vee0$, $t^-=(-t)\vee0$.  
The symbol $\sigg$ stands for the sign $+$ or $-$. For $h,h'\in\R^2$, $h\preceq h'$ means that $h\cdot e_1\le h'\cdot e_1$ and $h\cdot e_2\ge h'\cdot e_2$, and $h\prec h'$ means that $h\preceq h'$ and $h\ne h'$. We call this the \emph{southeast order}. The same symbol and the same name are used for the matching orders on directions, on paths, and on cocycles, which are introduced in Section~\ref{sec:setting}. The ending of a numbered remark is marked by a $\triangle$.

\section{Setting}
\label{sec:setting}

\subsection{Corner growth model}\label{sub:cgm}
Let $\Omega=\R^{\Z^2}$ with its Borel $\sigma$-algebra $\kS$, and let $\w=(\w_z)_{z\tsp\in\tsp\Z^2}$ denote both a generic element of $\Omega$ and the coordinate process. The shifts $T_z:\Omega\to\Omega$, $z\in\Z^2$, act by $(T_z\w)_x=\w_{x+z}$. Under the probability measure $\P$ on $(\Omega,\kS)$, the weights are i.i.d.\ with common marginal law $\mu$. $\E$ denotes expectation under $\P$. Throughout we assume
\begin{enumerate} [label={\rm(A\arabic*)}] \itemsep=2pt
\item\label{A1} $\mu$ is not a point mass,
\item\label{A2} $\E\bigl[(\w_0^-)^{p'}\bigr]<\infty$ for some $p'>2$, and
\item\label{A3} $\E\bigl[(\w_0^+)^{p''}\bigr]<\infty$ for some $p''>4$.
\end{enumerate}
Remark~\ref{rk:assumptions} explains where these assumptions are used.

The \emph{antidiagonal level} of $z\in\R^2$ is $\level(z)=z\cdot\ed=z_1+z_2$. For $A\subset\Z^2$ let $\kS_A=\sigma\{\w_z:z\in A\}$ be the $\sigma$-algebra generated by the weights in $A$, and for $m\in\Z$ let
\begin{equation}\label{eq:kSm}
\kS_m=\kS_{\{z\tsp\in\tsp\Z^2:\,\level(z)\ge m\}}
\end{equation}
be the $\sigma$-algebra generated by the weights on levels $m$ and above. An \emph{admissible path} is a finite or infinite sequence $x_{m:n}=(x_i)_{m\le i\le n}$ of lattice points with $x_{i+1}-x_i\in\{e_1,e_2\}$ and $\level(x_i)=i$ for all $i$. For a path $\pi$, $x\in\pi$ means that $x$ is a vertex on $\pi$. When $u\le v$ are vertices on $\pi$, $\pi_{u:v}$ is its segment from $u$ to $v$, $\pi_{u:n}$ is its segment from $u$ to its vertex $\pi_n$ on level $n$, and $\pi_{u:\infty}$ is the part of the path that starts at $u$. For two admissible paths, $x_\bbullet\preceq y_\bbullet$ means that $x_i\preceq y_i$ for every level $i$ common to both. Two semi-infinite paths \emph{coalesce} if $x_i=y_i$ for all large enough $i$. Two admissible paths cannot exchange their order without sharing a vertex, because $x_i\cdot e_1-y_i\cdot e_1$ changes by $-1$, $0$, or $1$ from one level to the next. This is a consequence of  \emph{planarity}.

The \emph{weight} of a finite admissible path $x_{m:n}$ is \begin{equation}\label{eq:weight}
\pawgt(x_{m:n})=\pawgt(\w, x_{m:n})=\sum_{i=m}^{n-1}\w_{x_i} ,
\end{equation}
the last vertex excluded. For $u\le v$ in $\Z^2$ the \emph{last-passage time} from $u$ to $v$ is
\be\label{def:LPP}
\Lpp_{u,v}=\Lpp_{u,v}(\w)=\max\{\pawgt(\w, x_{u:v}):\ x_{u:v}\text{ an admissible path from $u$ to $v$}\}, \ \text{ with } \  \Lpp_{u,u}=0.
\ee
A maximizing path is a \emph{geodesic} from $u$ to $v$. A \emph{semi-infinite geodesic} out of $u$ is a semi-infinite admissible path out of $u$ all of whose finite segments are geodesics. It is \emph{trivial} if it is one of the two half-lines $u+\Z_{\ge0}e_1$ and $u+\Z_{\ge0}e_2$, and \emph{nontrivial} otherwise. The set of semi-infinite geodesics out of $u$ is denoted by $\Geo_u^\w$. 

The following monotonicity of last-passage  increments  comes from the well-known path-crossing argument, which is another consequence of planarity. See Appendix~\ref{app:inputs} for a proof. 

\begin{lemma}\label{lem:crossing}{\rm\cite[Lemma~6.3]{Geo-Ras-Sep-17-ptrf-1}}
Fix $\w\in\Omega$. Let $x\in\Z^2$ and let $v,v'\in\Z^2$ satisfy $v\preceq v'$, that is, $v\cdot e_1\le v'\cdot e_1$ and $v\cdot e_2\ge v'\cdot e_2$. 
\begin{enumerate} [label={\rm(\alph*)}, ref={\rm(\alph*)}] \itemsep=3pt
\item\label{cross:1} If $x+e_1\le v$ and $x+e_1\le v'$, then $\Lpp_{x,v}-\Lpp_{x+e_1,v}\ge\Lpp_{x,v'}-\Lpp_{x+e_1,v'}$.
\item\label{cross:2} If $x+e_2\le v$ and $x+e_2\le v'$, then $\Lpp_{x,v}-\Lpp_{x+e_2,v}\le\Lpp_{x,v'}-\Lpp_{x+e_2,v'}$.
\end{enumerate}
\end{lemma}

The set of directions into the first quadrant is denoted by  $\Uset=[e_2, e_1]=\{(t,1-t):0\le t\le1\}$  and $\ri\Uset=\{(t,1-t):0< t<1\}$ is its relative interior. For $\xi,\zeta\in\Uset$, $\xi\preceq\zeta$ if and only if $\xi\cdot e_1\le\zeta\cdot e_1$. For $V\subset\Uset$, a sequence $x_n\in\Z^2$ with $\abs{x_n}_1\to\infty$ is \emph{directed into} $V$, or \emph{$V$-directed}, if all the limit points of $x_n/\abs{x_n}_1$, as $n\to\infty$, lie in $V$. A semi-infinite admissible path $x_\bbullet$ is $V$-directed if all the limit points of $x_n/n$ lie in $V$, and \emph{$\xi$-directed} if $x_n/n\to\xi$,  as $n\to\infty$.

\subsection{Cocycles and their geodesics}\label{sub:cocycles}
A function $B:\Z^2\times\Z^2\to\R$ is a \emph{cocycle} if
\begin{equation}\label{eq:cocycle}
B(x,y)+B(y,z)=B(x,z)\qquad\text{for all }x,y,z\in\Z^2 .
\end{equation}
Given weights $\w\in\Omega$, a cocycle $B$ is \emph{$\w$-recovering} if
\begin{equation}\label{eq:recovery}
B(x,x+e_1)\wedge B(x,x+e_2)=\w_x\qquad\text{for all }x\in\Z^2 .
\end{equation}
When the environment $\w$ is clear from the context, an $\w$-recovering cocycle is also called a \emph{recovering cocycle}.
For two cocycles, $B\preceq B'$ means that
\begin{equation}\label{eq:order-B}
B(x,x+e_1)\ge B'(x,x+e_1)\quad\text{and}\quad B(x,x+e_2)\le B'(x,x+e_2)\qquad\text{for all }x\in\Z^2 .
\end{equation}
Let $B$ be an $\w$-recovering cocycle. A finite or infinite admissible path $x_\bbullet$ is a \emph{$B$-geodesic} if every pair $x_i,x_{i+1}$ of consecutive vertices on the path satisfies $B(x_i,x_{i+1})=\w_{x_i}$. Since $B(x,x+e_i)\ge\w_x$, every admissible path $x_{m:n}$ satisfies $\pawgt(x_{m:n})\le B(x_m,x_n)$, with equality if and only if $x_{m:n}$ is a $B$-geodesic. Therefore
\begin{equation}\label{eq:calibration}
\begin{aligned}
&\Lpp_{u,v}\le B(u,v)\qquad\text{for all $u\le v$, and}\\
&\Lpp_{u,v}=B(u,v)\qquad\text{if and only if there exists a $B$-geodesic from $u$ to $v$.}
\end{aligned}
\end{equation}
In particular every $B$-geodesic is a geodesic.

By the cocycle property, $B(x+e_1,x+e_2)=B(x,x+e_2)-B(x,x+e_1)$ for every cocycle $B$ and $x\in\Z^2$. We say that a cocycle $B$ has a \emph{tie} at $x$ if
\begin{equation}\label{eq:F}
B(x,x+e_1)=B(x,x+e_2),\quad\text{equivalently, if}\quad B(x+e_1,x+e_2)=0.
\end{equation}
If $B$ is $\w$-recovering, then by \eqref{eq:recovery}
\begin{equation}\label{eq:F-inc}
B(x,x+e_1)=\w_x+B(x+e_1,x+e_2)^-\quad\text{and}\quad B(x,x+e_2)=\w_x+B(x+e_1,x+e_2)^+ .
\end{equation}
By \eqref{eq:order-B}, 
\begin{equation}\label{eq:diag-mono}
B\preceq B' \ \text{ implies } \ 
B(x+e_1,x+e_2)\le B'(x+e_1,x+e_2)\quad\text{for all $x\in\Z^2$.}
\end{equation}

A $B$-geodesic has no choice at a vertex at which $B$ has no tie. At a tie both steps are allowed. For an $\w$-recovering cocycle $B$, $u\in\Z^2$, and $i\in\{1,2\}$, let $\cgeod^{B,u,e_i}$ denote  the semi-infinite admissible path out of $u$ that takes the step $e_i$ at the ties of $B$. That is, it obeys the following rule at each vertex $x=\cgeod^{B,u,e_i}_{\level(x)}$:
\begin{equation}\label{eq:tiebreak-t}
\cgeod^{B,u,e_i}_{\level(x)+1}=
\begin{cases}
x+e_1&\text{if }B(x,x+e_1)<B(x,x+e_2),\\
x+e_2&\text{if }B(x,x+e_1)>B(x,x+e_2),\\
x+e_i&\text{if }B(x,x+e_1)=B(x,x+e_2).
\end{cases}
\end{equation}
$\cgeod^{B,u,e_i}$ is a $B$-geodesic by \eqref{eq:recovery}.

\section{Inputs from earlier work}
\label{sec:inputs}

This section collects the known results we use. These are the shape theorem \cite{Mar-04}, the differentiability of the shape function \cite{Jan-Ras-Sep-26-diff-}, and properties of Busemann functions and geodesics  from our earlier work \cite{Geo-Ras-Sep-17-ptrf-1,Geo-Ras-Sep-17-ptrf-2,Jan-Ras-20-aop,Jan-Ras-Sep-23,Gro-Jan-Ras-25-jsp,Jan-Ras-Sep-26}. 
Now that the shape function is known to be differentiable, some of the latter results take a sharper form.  Appendix~\ref{app:inputs} presents the results  in the form in which we use them, under the assumptions \ref{A1}--\ref{A3}.
 
\subsection{The shape function and its faces}\label{sub:shape}
Under \ref{A2} and \ref{A3} there exists a deterministic function $g$ on $\R^2_{\ge0}$ that is concave, symmetric, positively $1$-homogeneous, and continuous up to the boundary, such that almost surely
\begin{equation}\label{eq:shape}
\lim_{n\to\infty}\,n^{-1}\max_{z\tsp\in\tsp\Z^2_{\ge0}:\,\abs z_1=n}\abs{\Lpp_{0,z}-g(z)}=0 .
\end{equation}
This is the shape theorem \cite[Theorem~5.1]{Mar-04}. The following is the main result of \cite{Jan-Ras-Sep-26-diff-}.

\begin{theorem}{\rm\cite[Theorem~2.1]{Jan-Ras-Sep-26-diff-}}\label{thm:diff}
Under \ref{A1}--\ref{A3}, $g$ is differentiable on $\R^2_{>0}$.
\end{theorem}

By Theorem~\ref{thm:diff} and concavity, $g$ is continuously differentiable on $\R^2_{>0}$ \cite[Theorem~25.5]{Roc-70}. The \emph{tilt} and the \emph{$g$-face}  of a direction $\xi\in\ri\Uset$ are  
\begin{equation}\label{eq:face}
\tiltof{\xi}=-\nabla g(\xi)\qquad\text{and}\qquad\Uset_\xi=\{\zeta\in\ri\Uset:\ \nabla g(\zeta)=\nabla g(\xi)\}.
\end{equation}
 The sign convention   follows \cite{Jan-Ras-20-aop,Jan-Ras-Sep-26}, which utilize duality between tilts and directions.  
The next lemma collects the properties of the tilts and the $g$-faces that we use. 

\begin{lemma}\label{lem:faces}
Assume \ref{A1}--\ref{A3}.
\begin{enumerate} [label={\rm(\alph*)}, ref={\rm(\alph*)}] \itemsep=3pt
\item\label{faces:mono} The map $\xi\mapsto\tiltof{\xi}$ is continuous and nondecreasing: if $\xi\preceq\zeta$ in $\ri\Uset$ then $\tiltof{\xi}\preceq\tiltof{\zeta}$. If $\tiltof{\xi}\prec\tiltof{\zeta}$ then $\tiltof{\xi}\cdot e_1<\tiltof{\zeta}\cdot e_1$ and $\tiltof{\xi}\cdot e_2>\tiltof{\zeta}\cdot e_2$.

\item\label{faces:face} Let $\xi\in\ri\Uset$. Then $g(\zeta)\le\nabla g(\xi)\cdot\zeta$ for all $\zeta\in\Uset$, and equality holds exactly on $\Uset_\xi$. The $g$-face $\Uset_\xi$ is a closed segment contained in $\ri\Uset$, possibly a single point:
\begin{equation}\label{eq:face-ends}
\Uset_\xi=[\underline\xi,\overline\xi]\qquad\text{with}\quad e_2\prec\underline\xi\preceq\xi\preceq\overline\xi\prec e_1 .
\end{equation}
Two $g$-faces are equal or disjoint, and $\tiltof{\xi}\prec\tiltof{\zeta}$ if and only if $\overline\xi\prec\underline\zeta$.
\end{enumerate}
\end{lemma}

We call $\Uset_\xi=[\underline\xi,\overline\xi]$ \emph{nondegenerate} if $\underline\xi\prec\overline\xi$.
By part \ref{faces:face}, the $g$-faces are the maximal closed segments of $\ri\Uset$ on which $g$ is affine, together with the single directions  that lie on no such nondegenerate segment. Two directions have the same tilt if and only if they lie in the same $g$-face.

\begin{remark}\label{rk:perc}
If $\mu$ has no atoms, then $\Uset_\xi=\{\xi\}$ for all $\xi\in\ri\Uset$. This follows from the strict concavity of the shape function, which will be shown in the forthcoming paper \cite{Ras-Sep-26-concave-}, whose arguments adapt the methods of \cite{Ope-26-convdiff}. The results of this paper do not use this fact.  
\end{remark}

\subsection{Busemann functions and the Busemann process}\label{sub:bus}
The next theorem describes the Busemann
function associated with a direction.

\begin{theorem}\label{thm:fixed}
Assume \ref{A1}--\ref{A3}. Fix $\xi\in\ri\Uset$. There exist a measurable function $B^\xi:\Omega\times\Z^2\times\Z^2\to\R$ and a shift-invariant event $\Omega_\xi$ of full probability such that the following hold for each $\w\in\Omega_\xi$. For every $\Uset_\xi$-directed sequence $v_n\in\Z^2$, 
\begin{equation}\label{eq:buslim}
B^\xi(\w,x,y)=\lim_{n\to\infty}\bigl(\Lpp_{x,v_n}(\w)-\Lpp_{y,v_n}(\w)\bigr)\qquad\text{for all }x,y\in\Z^2 .
\end{equation}
Consequently, for all $u\in\Z^2$ and $x,y\in u+\Z^2_{\ge0}$, $B^\xi(x,y)$ is almost surely $\kS_{u+\Z^2_{\ge0}}$-measurable.

Moreover, $B^\xi(\w)$ is an $\w$-recovering cocycle and $B^\xi(\w,x+z,y+z)=B^\xi(T_z\w,x,y)$ for all $x,y,z\in\Z^2$. For all $x,y\in\Z^2$, $B^\xi(x,y)$ is integrable and
\begin{equation}\label{eq:mean}
\E[B^\xi(x,y)]=\nabla g(\xi)\cdot(y-x).
\end{equation}
\end{theorem}
 
The cocycles of Theorem~\ref{thm:fixed} can be coupled into a \emph{Busemann  process}   indexed by directions $\xi\in\ri\Uset$ and signs $\sigg\in\{-,+\}$. The signs are consistent with one-sided limits in the direction parameter.

\begin{theorem}\label{thm:bus}
Assume \ref{A1}--\ref{A3}. There exist Borel functions $(\xi,\w,x,y)\mapsto B^{\xi\sig}(\w,x,y)$ on $\ri\Uset\times\Omega\times\Z^2\times\Z^2$, one for each sign $\sigg\in\{-,+\}$, and a shift-invariant event $\Omega_1$ of full probability, such that the following hold for each $\w\in\Omega_1$ and all $\xi,\zeta\in\ri\Uset$ and $\sigg\in\{-,+\}$.
\begin{enumerate} [label={\rm(\alph*)}, ref={\rm(\alph*)}] \itemsep=3pt
\item\label{bus:coc} $B^{\xi\sig}(\w)$ is an $\w$-recovering cocycle, and $B^{\xi\sig}(\w,x+z,y+z)=B^{\xi\sig}(T_z\w,x,y)$ for all $x,y,z\in\Z^2$.

\item\label{bus:mono} 
For $\xi\prec\zeta$, 
\be\label{t.mono} 
B^{\xi-}(\w)\preceq B^{\xi+}(\w)\preceq B^{\zeta-}(\w)\preceq B^{\zeta+}(\w) \ee 
in the southeast order of \eqref{eq:order-B}. The Busemann process is constant on nondegenerate $g$-faces. Precisely, if $\underline\xi\preceq\xi\prec\zeta\preceq\overline\xi$, then
\be\label{eq:face-const}
B^{\xi-}(\w)=B^{\xi+}(\w)=B^{\zeta-}(\w)=B^{\zeta+}(\w).
\ee
In particular, $B^{\xi-}(\w)=B^{\xi+}(\w)$ if $\Uset_\xi\ne\{\xi\}$.  

\item\label{bus:cont} For all $x,y\in\Z^2$ and both signs $\sigg\in\{-,+\}$,
\begin{equation}\label{eq:bus-cont}
\begin{aligned}
\lim_{\substack{\zeta\tsp\to\tsp\overline\xi\\ \overline\xi\tsp\prec\tsp\zeta}}B^{\zeta\sig}(\w,x,y)&=B^{\overline\xi+}(\w,x,y)=B^{\xi+}(\w,x,y)\qquad\text{and}\\
\lim_{\substack{\zeta\tsp\to\tsp\underline\xi\\ \zeta\tsp\prec\tsp\underline\xi}}B^{\zeta\sig}(\w,x,y)&=B^{\underline\xi-}(\w,x,y)=B^{\xi-}(\w,x,y).
\end{aligned}
\end{equation}

\item\label{bus:axes} For all $x\in\Z^2$, $i\in\{1,2\}$, and both signs $\sigg\in\{-,+\}$,  
\begin{equation}\label{eq:axes}
\lim_{\ri\Uset\tsp\ni\tsp\zeta\tsp\to\tsp e_i}B^{\zeta\sig}(\w,x,x+e_i)=\w_x\qquad\text{and}\qquad\lim_{\ri\Uset\tsp\ni\tsp\zeta\tsp\to\tsp e_i}B^{\zeta\sig}(\w,x,x+e_{3-i})=\infty .
\end{equation}

\item\label{bus:dir} Every nontrivial semi-infinite geodesic is $\Uset_\xi$-directed for some $\xi\in\ri\Uset$.

\item\label{bus:geo} Every semi-infinite $B^{\xi\sig}(\w)$-geodesic is $\Uset_\xi$-directed.

\item\label{bus:A} Let $\pi$ be a $\Uset_\xi$-directed semi-infinite geodesic.  Then the limit
\begin{equation}\label{eq:Api}
\Busgeo_\pi(x,y)=\lim_{n\to\infty}\bigl(\Lpp_{x,\pi_n}-\Lpp_{y,\pi_n}\bigr)
\end{equation}
exists for all $x,y\in\Z^2$.  $\Busgeo_\pi$ is an $\w$-recovering cocycle, $\pi$ is an $\Busgeo_\pi$-geodesic, and
\begin{equation}\label{eq:sandwich}
B^{\xi-}(\w)\preceq\Busgeo_\pi\preceq B^{\xi+}(\w).
\end{equation}
In particular, if $B^{\xi-}(\w)=B^{\xi+}(\w)$, then every $\Uset_\xi$-directed semi-infinite geodesic is a $B^{\xi\pm}(\w)$-geodesic.

\item\label{bus:extremal} Let $u\in\Z^2$. The paths $\cgeod^{B^{\xi-}(\w),u,e_2}$ and $\cgeod^{B^{\xi+}(\w),u,e_1}$ are $\Uset_\xi$-directed semi-infinite geodesics out of $u$, and every $\Uset_\xi$-directed semi-infinite geodesic $\pi$ out of $u$ satisfies
\begin{equation}\label{eq:extremal}
\cgeod^{B^{\xi-}(\w),u,e_2}\preceq\pi\preceq\cgeod^{B^{\xi+}(\w),u,e_1}.
\end{equation}
\end{enumerate}
\smallskip
For each fixed direction $\xi\in\ri\Uset$, $\P(B^{\xi-}=B^{\xi+})=1$, and the function $B^\xi=B^{\xi-}=B^{\xi+}$ is the cocycle of Theorem~\ref{thm:fixed}.
\end{theorem}

The cocycle $\Busgeo_\pi$ of part \ref{bus:A} is the \emph{Busemann function} of the geodesic $\pi$, the last-passage analogue of the function that Busemann introduced for rays in metric $g$-spaces in \cite{Bus-55}.

The set of \emph{jump directions} of the Busemann process in the environment $\w\in\Omega_1$ is denoted by \begin{equation}\label{eq:jumps}
\jumps^\w=\{\xi\in\ri\Uset:\ \exists x,y\in\Z^2 \text{ such that }  B^{\xi-}(\w,x,y)\ne B^{\xi+}(\w,x,y)\}. 
\end{equation}
We call directions $\xi\in(\ri\Uset)\setminus\jumps^\w$   \emph{continuity directions}. 
By Theorem~\ref{thm:bus}\ref{bus:mono}--\ref{bus:cont}, $\jumps^\w$ is at most countable and $\Uset_\xi=\{\xi\}$ for each $\xi\in\jumps^\w$.   By the last statement of Theorem~\ref{thm:bus}, $\P(\xi\in\jumps^\w)=0$ for each $\xi\in\ri\Uset$.  At a continuity direction we write $B^\xi(\w)$ for the common value of $B^{\xi-}(\w)$ and $B^{\xi+}(\w)$. For a fixed direction $\xi$ this agrees almost surely with the cocycle of Theorem~\ref{thm:fixed}, again by the last statement of Theorem~\ref{thm:bus}.

By Theorem~\ref{thm:bus}\ref{bus:extremal}, 
we can call $\cgeod^{B^{\xi-}(\w),u,e_2}$ the \emph{leftmost} and $\cgeod^{B^{\xi+}(\w),u,e_1}$ the \emph{rightmost} $\Uset_\xi$-directed geodesic out of $u$.

\section{Results}
\label{sec:results}

We start with general weights  and then  specialize to continuous marginals.

\begin{theorem}\label{thm:main}
Assume \ref{A1}--\ref{A3}. There exists a shift-invariant event $\Omega_2\subset\Omega_1$ of full probability such that the following holds for every $\w\in\Omega_2$. For every $\xi\in\ri\Uset$, every $\Uset_\xi$-directed semi-infinite geodesic is a $B^{\xi-}(\w)$-geodesic or a $B^{\xi+}(\w)$-geodesic.
\end{theorem}

At a continuity direction where $B^{\xi}(\w)=B^{\xi\pm}(\w)$, Theorem~\ref{thm:main} is contained in Theorem~\ref{thm:bus}\ref{bus:A}, because then \eqref{eq:sandwich} forces $\Busgeo_\pi=B^\xi(\w)$. The novelty is  in the jump directions. 
Together with Theorem~\ref{thm:bus}\ref{bus:dir}--\ref{bus:geo}, 
Theorem~\ref{thm:main} 
gives a complete characterization:  
\begin{equation}\label{eq:all-geo}
\begin{aligned}
&\text{in each environment $\w\in\Omega_2$, the nontrivial semi-infinite geodesics are }\\[-3pt] 
&\text{exactly the semi-infinite $B^{\xi\sig}(\w)$-geodesics across  $\xi\in\ri\Uset$ and $\sigg\in\{-,+\}$.}
\end{aligned}
\end{equation}

The next result is for weights with a continuous distribution. In this case, almost surely, no two distinct finite admissible paths have the same weight. So there exists a unique geodesic between any two points $u\le v$, and two semi-infinite geodesics out of the same vertex that separate do not meet again. The geodesics out of a vertex $u$ then form a tree. By Theorem~\ref{thm:bus}\ref{bus:extremal}, this tree has at least one infinite path directed into each $g$-face. The next theorem says that it has at most two. 

\begin{theorem}\label{thm:two}
Assume \ref{A1}--\ref{A3} and that $\mu$ has no atoms. There exists a shift-invariant event $\Omega_3\subset\Omega_2$ of full probability such that the following hold for every $\w\in\Omega_3$, $\xi\in\ri\Uset$, and $u\in\Z^2$.
\begin{enumerate} [label={\rm(\alph*)}, ref={\rm(\alph*)}] \itemsep=3pt
\item\label{two:tie} If $\xi\in\jumps^\w$, then neither $B^{\xi-}(\w)$ nor $B^{\xi+}(\w)$ has a tie at any vertex. Consequently, for both signs $\sigg\in\{-,+\}$, $\cgeod^{B^{\xi\sig}(\w),u,e_1}=\cgeod^{B^{\xi\sig}(\w),u,e_2}$ is the only semi-infinite $B^{\xi\sig}(\w)$-geodesic out of $u$.

\item\label{two:cont} If $\xi\notin\jumps^\w$, then all ties of $B^\xi(\w)$ lie on the same antidiagonal. That is,  if $B^\xi(\w)$ has a tie at $x$ and a tie at $y$, then $\level(x)=\level(y)$.

\item\label{two:two} The only $\Uset_\xi$-directed elements of $\Geo_u^\w$ are the leftmost one $\cgeod^{B^{\xi-}(\w),u,e_2}$ and the rightmost one $\cgeod^{B^{\xi+}(\w),u,e_1}$. In particular, there exist at most two $\Uset_\xi$-directed geodesics  in $\Geo_u^\w$.

\item\label{two:all} The elements of $\Geo_u^\w$ are the two trivial geodesics $u+\Z_{\ge0}e_1$ and $u+\Z_{\ge0}e_2$ and the geodesics $\cgeod^{B^{\zeta-}(\w),u,e_2}$ and $\cgeod^{B^{\zeta+}(\w),u,e_1}$ for $\zeta\in\ri\Uset$.
\end{enumerate}
\end{theorem}
\begin{corollary}\label{cor:dir}
Assume \ref{A1}--\ref{A3} and that $\mu$ has no atoms, and let $\w\in\Omega_3$. Then for every $u\in\Z^2$ and every $\xi\in\Uset$ there are at most two $\xi$-directed elements of $\Geo_u^\w$.  
\end{corollary}

For exponential weights, Corollary~\ref{cor:dir} is Coupier's theorem \cite[Theorem~1(2)]{Cou-11} and Theorem~\ref{thm:two}\ref{two:all} is \cite[Theorem~3.11(d)]{Jan-Ras-Sep-23}, which relies on Coupier's theorem. 

\begin{remark}[Competition interfaces under a continuous distribution]
\label{rk:ci}
Assume that $\mu$ has no atoms. For $u\in\Z^2$, the \emph{competition interface}  out of $u$ is the path on the dual lattice that separates the vertices in $u+\Z_{\ge0}^2$ whose geodesic from $u$ passes through $u+e_1$ from those whose geodesic passes through $u+e_2$ \cite{Fer-Pim-05}. The results on competition interfaces in \cite[Theorems~2.6 and~2.8]{Geo-Ras-Sep-17-ptrf-2} apply here, as explained in Appendix~\ref{app:inputs}. In that paper, these results are stated in terms of the exposed points of $g$. By Theorem~\ref{thm:diff} and Lemma~\ref{lem:faces}\ref{faces:face}, a direction $\xi\in\ri\Uset$ is an exposed point if and only if $\Uset_\xi=\{\xi\}$. 
 With this translation, these theorems give the following almost surely. 
\begin{enumerate} \itemsep=2pt
    \item 
The competition interface out of a vertex $x$ has a random asymptotic direction $\xi_*(x)=\xi_*(\w,x)\in\ri\Uset$ 
whose $g$-face is the single point $\{\xi_*(x)\}$. 
\item\label{rkci:two}  $\xi_*(x)$ is the unique direction $\xi$ for which there exist two $\Uset_\xi$-directed semi-infinite geodesics out of $x$ that separate at $x$. 

\item\label{rkci:set} The set of directions $\xi$ for which there exist at least two $\Uset_\xi$-directed geodesics out of $u$ 
is a countably infinite subset of $\{\xi_*(x):x\in u+\Z^2_{\ge0}\}$.
\end{enumerate}
Theorem~\ref{thm:two} adds that in each of the directions $\xi$ of item~(\ref{rkci:set})
there exist exactly two geodesics out of $u$, the leftmost and the rightmost one. They separate at some vertex $x$, and then $\xi=\xi_*(x)$ by item~(\ref{rkci:two}).
\end{remark}

\begin{remark}[Ties in continuity directions]\label{rk:cont-ties}
Assume that $\mu$ has no atoms. Almost surely, for every $\xi\notin\jumps^\w$ and $x\in\Z^2$, $B^\xi(\w)$ has a tie at $x$ if and only if $\xi=\xi_*(x)$. This follows from Theorem~\ref{thm:bus}\ref{bus:geo}--\ref{bus:A} and Remark~\ref{rk:ci}(\ref{rkci:two}). Theorem~\ref{thm:two}\ref{two:cont} says that this can happen only for vertices $x$ on one antidiagonal. We expect that it does not happen at all, that is, that $B^\xi(\w)$ has no ties and that $\xi_*(x)\in\jumps^\w$ for all $x\in\Z^2$. This is the case for exponential weights. Indeed, by \cite[Theorems~3.10(a),(c) and~3.11]{Jan-Ras-Sep-23},    almost surely under exponential weights, for every $\xi\notin\jumps^\w$ and every $x\in\Z^2$ there is a unique $\Uset_\xi$-directed semi-infinite geodesic out of $x$.  
\end{remark}

\begin{remark}[Weights with atoms]\label{rk:atoms}
When $\mu$ has atoms, there can be several geodesics between two points and there can be infinitely many semi-infinite geodesics out of a vertex that are directed into the same $g$-face. Theorem~\ref{thm:main} still describes all of them. The analogue of Theorem~\ref{thm:two} in this case concerns the semi-infinite geodesics out of a vertex that follow a given tie-breaking rule, which will be considered in work-in-progress \cite{Jan-Ras-Sep-26-bus-}.  
\end{remark}

\begin{remark}[Assumptions and inputs]\label{rk:assumptions}
The moment assumptions \ref{A2} and \ref{A3} enter only through the results of Section~\ref{sec:inputs}. The exponent $p''>4$ of the positive part in \ref{A3} is needed for the differentiability of the limit shape in Theorem~\ref{thm:diff}, which requires only an exponent $p'>1$ for the moment of the negative part \ref{A2}. The exponent $p'>2$ is needed to construct the Busemann cocycles \cite{Geo-Ras-Sep-17-ptrf-1,Geo-Ras-Sep-17-ptrf-2,Jan-Ras-20-aop,Jan-Ras-Sep-23,Jan-Ras-Sep-26}. 
Differentiability is used in the subdivision step in \eqref{eq:chain-eta} in the proof of Proposition~\ref{pr:nocharge}. It requires that the means in \eqref{eq:mean} of the Busemann functions of deterministic directions on the two sides of a $g$-face converge to a common limit.
\end{remark}

\begin{remark}[Busemann functions of geodesics]\label{rk:third}
Let $\Omega_2$ be the event of Theorem~\ref{thm:main}. Let $\w\in\Omega_2$, $\xi\in\jumps^\w$, and let $\pi$ be a $\Uset_\xi$-directed semi-infinite geodesic. Theorem~\ref{thm:main} says that $\pi$ is a geodesic of $B^{\xi-}(\w)$ or of $B^{\xi+}(\w)$. We remark that this does not necessarily imply that the Busemann function $\Busgeo_\pi$ of \eqref{eq:Api} is one of these two cocycles $B^{\xi\pm}(\w)$. 
\end{remark}

\section{Discrete Jacobian determinants and Green's theorem}
\label{sec:circ} This section is deterministic, so we fix $\w \in\Omega$.  The \emph{potential} of a cocycle $B$ is the function $b_B(x)=B(0,x)$ on $\Z^2$, so that $B(x,y)=b_B(y)-b_B(x)$. An \emph{east edge} is an ordered pair $(x,x+e_1)$ and a \emph{south edge} is an ordered pair $(x,x-e_2)$, with $x\in\Z^2$.  
A \emph{down-right path} $y_\bbullet$ is a sequence of nearest-neighbor lattice points with increments  $y_i-y_{i-1}\in\{e_1,-e_2\}$. A function $\phi:\Z^2\to\R$ is \emph{nondecreasing along down-right paths}, or equivalently along east and south edges, if  
\begin{equation}\label{eq:es}
\phi(x)\le\phi(x+e_1)\qquad\text{and}\qquad\phi(x)\le\phi(x-e_2)\qquad\text{for all }x\in\Z^2 .
\end{equation}
By \eqref{eq:order-B}, two cocycles satisfy $B_1\preceq B_2$ if and only if $b_{B_1}-b_{B_2}$ is nondecreasing along down-right paths. 

For recovering cocycles $B_1\preceq B_2\preceq B_3$ and $z\in\Z^2$ let
\begin{equation}\label{eq:J}
J_z(B_1,B_2,B_3)=\bigl(B_1(z-e_1,z)-B_2(z-e_1,z)\bigr)\bigl(B_3(z-e_2,z)-B_2(z-e_2,z)\bigr).
\end{equation}
Both factors are nonnegative by \eqref{eq:order-B}, so 
\begin{align}\label{Jz>0}
J_z(B_1,B_2,B_3)\ge0.
\end{align}
In terms of the functions
\begin{equation}\label{eq:phipsi}
\phi=b_{B_1}-b_{B_2}\qquad\text{and}\qquad\psi=b_{B_2}-b_{B_3},
\end{equation}
which are nondecreasing along down-right paths,
\begin{equation}\label{eq:J-phipsi}
J_z(B_1,B_2,B_3)=\bigl(\phi(z)-\phi(z-e_1)\bigr)\bigl(\psi(z-e_2)-\psi(z)\bigr).
\end{equation}
Thus $J_z(B_1,B_2,B_3)>0$ if and only if $\phi$ increases strictly along the east edge into $z$ and $\psi$ increases strictly along the south edge out of $z$.

Throughout this section, analogies with the continuum setting  motivate the arguments. For smooth functions $\phi$ and $\psi$ on $\R^2$, 
$\det D(\phi,\psi)=\partial_1\phi\,\partial_2\psi-\partial_2\phi\,\partial_1\psi$
is the Jacobian determinant of the map $(\phi,\psi)$. By equality of mixed
partial derivatives,
$\det D(\phi,\psi)=\partial_2(\psi\,\partial_1\phi)-\partial_1(\psi\,\partial_2\phi)$. Let $Q$ be a square with $\partial Q$ oriented counterclockwise.  Green's theorem gives
\begin{equation}\label{eq:green}
-\iint_Q\det D(\phi,\psi)\,dA
=\iint_Q\bigl[\partial_1(\psi\,\partial_2\phi)-\partial_2(\psi\,\partial_1\phi)\bigr]\,dA
=\oint_{\partial Q}\psi\,(\partial_1\phi\,dx+\partial_2\phi\,dy)
=\oint_{\partial Q}\psi\,d\phi.
\end{equation}
If $\phi$ and $\psi$ are nondecreasing along down-right paths, then $\partial_1\phi\ge0$, $\partial_1\psi\ge0$, $\partial_2\phi\le0$, and $\partial_2\psi\le0$. The negative of the Jacobian determinant $-\det D(\phi,\psi)=\partial_1\phi\,(-\partial_2\psi)-(-\partial_2\phi)\,\partial_1\psi
$ is then a difference of two nonnegative products. 

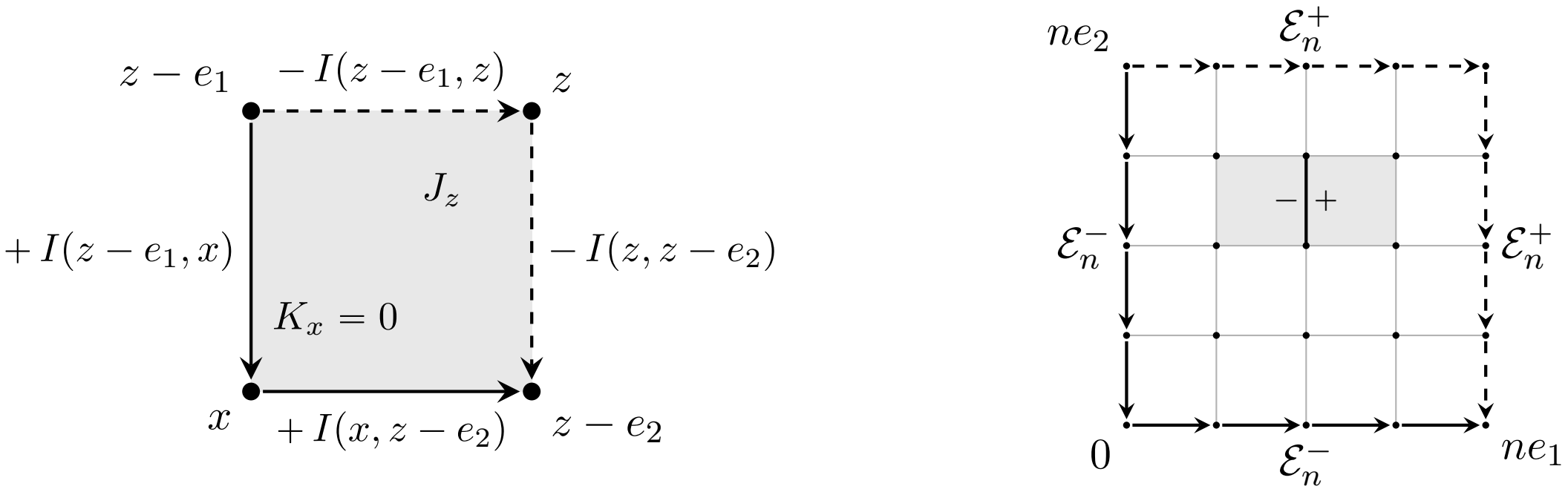
\begin{figure}[t]
\centering
\begin{tikzpicture}[>=stealth]
\begin{scope}[scale=2.5,>={Stealth[length=5.8pt,width=5.8pt,inset=2.2pt,line width=0pt]}]
  \coordinate (x) at (0,0);
  \coordinate (vp) at (1,0);
  \coordinate (v) at (0,1);
  \coordinate (z) at (1,1);
  \fill[gray!18] (x) rectangle (z);
  \draw[thick,->,shorten >=3pt,shorten <=3pt] (v) -- (x) node[midway,left] {\small$+\,I(z-e_1,x)$};
  \draw[thick,->,shorten >=3pt,shorten <=3pt] (x) -- (vp) node[midway,below=1pt] {\small$+\,I(x,z-e_2)$};
  \draw[thick,dashed,->,shorten >=3pt,shorten <=3pt] (v) -- (z) node[midway,above=1pt] {\small$-\,I(z-e_1,z)$};
  \draw[thick,dashed,->,shorten >=3pt,shorten <=3pt] (z) -- (vp) node[midway,right] {\small$-\,I(z,z-e_2)$};
  \foreach \p in {x,vp,v,z} \fill (\p) circle (0.9pt);
  \node[below left=1pt] at (x) {$x$};
  \node[below right=1pt] at (vp) {$z-e_2$};
  \node[above left=1pt] at (v) {$z-e_1$};
  \node[above right=1pt] at (z) {$z$};
  \node at (0.68,0.72) {\small$J_z$};
  \node at (0.3,0.26) {\small$K_x=0$};
  \node at (0.5,-0.6) {\small(a) $\ J_z-K_x=$ solid $-$ dashed};
\end{scope}
\begin{scope}[xshift=7.8cm,yshift=-0.3cm,scale=0.8]
  \fill[gray!18] (1,2) rectangle (3,3);
  \foreach \i in {1,2,3} {\draw[gray!60] (\i,0) -- (\i,4); \draw[gray!60] (0,\i) -- (4,\i);}
  \draw[thick] (2,2) -- (2,3);
  \node at (1.78,2.5) {\scriptsize$-$};
  \node at (2.22,2.5) {\scriptsize$+$};
  \foreach \j in {0,1,2,3} {
    \draw[thick,->,shorten >=1.5pt,shorten <=1.5pt] (0,\j+1) -- (0,\j);
    \draw[thick,->,shorten >=1.5pt,shorten <=1.5pt] (\j,0) -- (\j+1,0);
    \draw[thick,dashed,->,shorten >=1.5pt,shorten <=1.5pt] (\j,4) -- (\j+1,4);
    \draw[thick,dashed,->,shorten >=1.5pt,shorten <=1.5pt] (4,\j+1) -- (4,\j);
  }
  \foreach \i in {0,...,4} \foreach \j in {0,...,4} \fill (\i,\j) circle (1.1pt);
  \node[below left] at (0,0) {$0$};
  \node[below right] at (4,0) {$ne_1$};
  \node[above left] at (0,4) {$ne_2$};
  \node[left] at (0,2) {$\Ebd_n^-$};
  \node[below] at (2,0) {$\Ebd_n^-$};
  \node[above] at (2,4) {$\Ebd_n^+$};
  \node[right] at (4,2) {$\Ebd_n^+$};
  \node at (2,-1.5) {\small(b) Green's theorem};
\end{scope}
\end{tikzpicture}
\caption{\small (a) A plaquette with northeast corner $z$ and southwest corner $x=z-e_1-e_2$. The solid edges minus the dashed edges give $J_z-K_x$, and $K_x=0$ for recovering cocycles; this is \eqref{eq:square}. (b) The box $\{0,\dotsc,n\}^2$. In the sum of (a) over its plaquettes, each interior edge is a dashed edge of one plaquette and a solid edge of the next, which have opposite signs, so its two appearances cancel. The boundary contributions survive, which is \eqref{eq:circ}.}\label{fig:square}
\end{figure}

In  Lemma~\ref{lem:circ} below, which is the lattice analogue of Green's theorem applied to the negative Jacobian determinant $-\det D(\phi,\psi)$ with $\phi$ and $\psi$ in \eqref{eq:phipsi}, the first product becomes $J_z$ at the northeast corner $z$ of a plaquette and the second product becomes
\begin{equation}\label{eq:K}
K_x=\bigl(\phi(x)-\phi(x+e_2)\bigr)\bigl(\psi(x+e_1)-\psi(x)\bigr)
\end{equation}
at its southwest corner $x=z-e_1-e_2$. See Figure~\ref{fig:square}(a). A direct computation checks that $\w$-recovery implies that $K_x=0$.   $J_z$ is then on its own  a discrete negative Jacobian determinant and its sum over a box is the discrete line integral of $\psi\,d\phi$ around the boundary of the box. 

Returning to the continuum, for the square $Q=[0,n]^2$, Green's theorem also implies the bound
\begin{equation}\label{eq:green-bd}
-\iint_Q\det D(\phi,\psi)\,dA\le\bigl(\phi(ne_1)-\phi(ne_2)\bigr)\bigl(\psi(ne_1)-\psi(ne_2)\bigr).
\end{equation}
The right-hand side is the area of the rectangle $[\phi(ne_2),\phi(ne_1)]\times[\psi(ne_2),\psi(ne_1)]$, which contains the image of $Q$ under $(\phi,\psi)$. To see \eqref{eq:green-bd}, replace $\psi$ by $\psi-\psi(ne_2)$ in \eqref{eq:green}, which does not change the line integral. On $Q$ this function lies between $0$ and $\psi(ne_1)-\psi(ne_2)$. Along the left and bottom sides of $Q$, $\phi$ increases by $\phi(ne_1)-\phi(ne_2)$, and along the right and top sides, traversed counterclockwise, $\phi$ decreases. The inequality in \eqref{eq:circ-bd} below is the lattice version of the one in \eqref{eq:green-bd}.

For $n\in\N$, the boundary of the lattice box $\{0,\dotsc,n\}^2$ consists of the south edges of its left and right sides and of the east edges of its bottom and top sides. Let
\begin{equation}\label{eq:bd}
\begin{aligned}
\Ebd_n^-&=\bigl\{\bigl((j+1)e_2,\,je_2\bigr),\ \bigl(je_1,\,(j+1)e_1\bigr):\ 0\le j<n\bigr\},\\
\Ebd_n^+&=\bigl\{\bigl(ne_1+(j+1)e_2,\,ne_1+je_2\bigr),\ \bigl(je_1+ne_2,\,(j+1)e_1+ne_2\bigr):\ 0\le j<n\bigr\},
\end{aligned}
\end{equation}
and $\Ebd_n=\Ebd_n^-\cup\Ebd_n^+$. So $\Ebd_n^-$ is the set of south and east  edges on the left and bottom sides, and $\Ebd_n^+$  the set of edges on the right and top sides. See the illustration in Figure \ref{fig:square}(b).

\begin{lemma}[Discrete Green's theorem]\label{lem:circ}
Let $B_1\preceq B_2\preceq B_3$ be $\w$-recovering cocycles, and define $\phi$ and $\psi$ as in \eqref{eq:phipsi}. For an east or south edge $e=(x,y)$ let
\begin{equation}\label{eq:I}
I(e)=\bigl(\phi(y)-\phi(x)\bigr)\psi(y).
\end{equation}
Then for every $n\in\N$,
\begin{equation}\label{eq:circ}
\sum_{z\tsp\in\tsp\{1,\dotsc,n\}^2}J_z(B_1,B_2,B_3)=\sum_{e\tsp\in\tsp\Ebd_n^-}I(e)-\sum_{e\tsp\in\tsp\Ebd_n^+}I(e).
\end{equation}
Consequently,
\begin{equation}\label{eq:circ-bd}
\sum_{z\tsp\in\tsp\{1,\dotsc,n\}^2}J_z(B_1,B_2,B_3)\le\bigl(\phi(ne_1)-\phi(ne_2)\bigr)\bigl(\psi(ne_1)-\psi(ne_2)\bigr) .
\end{equation}
\end{lemma}

\begin{proof}
We prove the identity for a plaquette and then add over the plaquettes of the box. Let $z\in\Z^2$ and consider the plaquette with northeast corner $z$ and southwest corner $x=z-e_1-e_2$. See Figure~\ref{fig:square}(a). For every vertex $w$,
\begin{equation}\label{eq:two-step}
\begin{aligned}
&\bigl(\phi(z-e_2)-\phi(z-e_1)\bigr)\psi(z-e_2)-\bigl(\phi(w)-\phi(z-e_1)\bigr)\psi(w)\\
&\qquad-\bigl(\phi(z-e_2)-\phi(w)\bigr)\psi(z-e_2)=\bigl(\phi(w)-\phi(z-e_1)\bigr)\bigl(\psi(z-e_2)-\psi(w)\bigr).
\end{aligned}
\end{equation}
The second and third terms on the left are $I(z-e_1,w)$ and $I(w,z-e_2)$ when $(z-e_1,w)$ and $(w,z-e_2)$ are east or south edges.
For $w=z$ the right-hand side is $J_z(B_1,B_2,B_3)$ by the definition in \eqref{eq:J-phipsi}. For $w=x$ it is the product $K_x$ of \eqref{eq:K}, and by \eqref{eq:phipsi}
\[
K_x=\bigl(B_2(x,x+e_2)-B_1(x,x+e_2)\bigr)\bigl(B_2(x,x+e_1)-B_3(x,x+e_1)\bigr).
\]
We claim that $K_x=0$. Indeed, if $B_2(x,x+e_2)>B_1(x,x+e_2)$, then $B_2(x,x+e_2)>\w_x$, so $B_2(x,x+e_1)=\w_x$ by \eqref{eq:recovery}, and then $\w_x\le B_3(x,x+e_1)\le B_2(x,x+e_1)=\w_x$ by \eqref{eq:recovery} and \eqref{eq:order-B}. Subtracting \eqref{eq:two-step} for $w=z$ from \eqref{eq:two-step} for $w=x$ gives \begin{equation}\label{eq:square}
I(z-e_1,x)+I(x,z-e_2)-I(z-e_1,z)-I(z,z-e_2)=J_z(B_1,B_2,B_3).
\end{equation}
The four edges on the left are, in this order, the left, bottom, top, and right sides of the plaquette. Add \eqref{eq:square} over $z\in\{1,\dotsc,n\}^2$ (Figure~\ref{fig:square}(b)). An east edge in the interior of the box is the bottom side of one plaquette and the top side of another, and a south edge in the interior is the left side of one plaquette and the right side of another. These contributions cancel, and what remains is \eqref{eq:circ}. 

For \eqref{eq:circ-bd}, we argue as for \eqref{eq:green-bd}.
The increments $\phi(y)-\phi(x)$ over the edges $(x,y)\in\Ebd_n^-$ add up to $\phi(ne_1)-\phi(ne_2)$, and so do those over the edges in $\Ebd_n^+$. So the right-hand side of \eqref{eq:circ} does not change when a constant is added to $\psi$ in \eqref{eq:I}, and we may replace $\psi$ there by $\widetilde\psi=\psi-\psi(ne_2)$. For every vertex $y\in\{0,\dotsc,n\}^2$ a down-right path   from $ne_2$  to $ne_1$ goes through $y$, so $0\le\widetilde\psi(y)\le\psi(ne_1)-\psi(ne_2)$. Since $\phi(y)-\phi(x)\ge0$ for every east or south edge $(x,y)$, the sum over $\Ebd_n^+$ is then nonnegative, and the sum over $\Ebd_n^-$ is at most $\bigl(\psi(ne_1)-\psi(ne_2)\bigr)\bigl(\phi(ne_1)-\phi(ne_2)\bigr)$.
\end{proof}

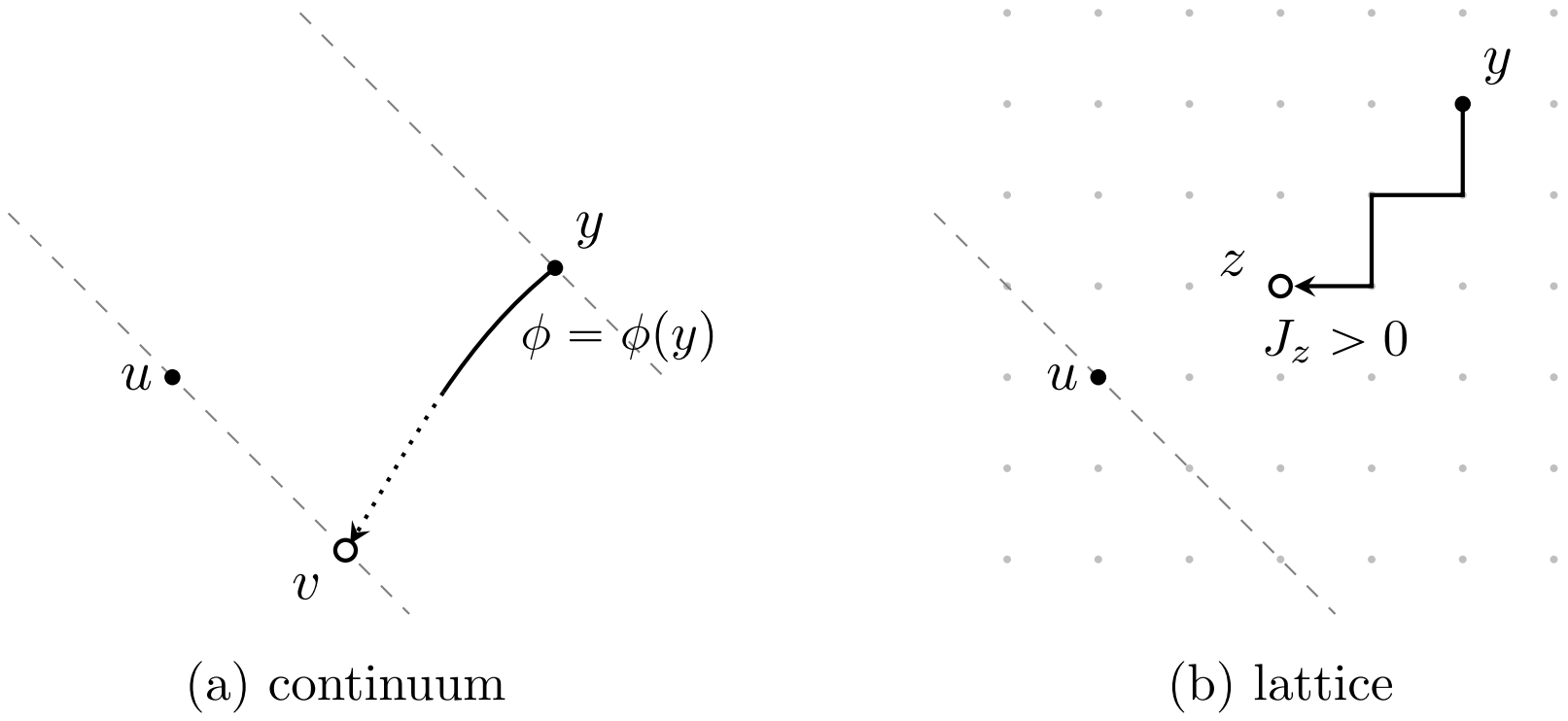
\begin{figure}[ht]
\centering
\begin{tikzpicture}[>=stealth]
\begin{scope}[scale=0.62]
  \draw[dashed,gray] (-1.8,1.8) -- (2.6,-2.6);
  \draw[dashed,gray] (1.4,4.0) -- (5.4,0);
  \draw[thick] (4.2,1.2) .. controls (3.7,0.8) and (3.325,0.35) .. (2.975,-0.1625);
  \draw[thick,dotted,->] (2.975,-0.1625) .. controls (2.625,-0.675) and (2.3,-1.25) .. (1.95,-1.83);
  \fill (0,0) circle (2.5pt) node[left] {$u$};
  \draw[thick,fill=white] (1.9,-1.9) circle (3.2pt);
  \node[below left] at (1.85,-1.95) {$v$};
  \fill (4.2,1.2) circle (2.5pt) node[above right] {$y$};
  \node[right] at (3.6,0.45) {\small$\phi=\phi(y)$};
  \node at (1.9,-3.4) {\small(a) continuum};
\end{scope}
\begin{scope}[xshift=6.3cm,scale=0.62]
  \foreach \i in {-1,...,5} \foreach \j in {-2,...,4} \fill[gray!50] (\i,\j) circle (1.2pt);
  \draw[dashed,gray] (-1.8,1.8) -- (2.6,-2.6);
  \draw[thick,->] (4,3) -- (4,2) -- (3,2) -- (3,1) -- (2.15,1);
  \fill (0,0) circle (2.5pt) node[left] {$u$};
  \fill (4,3) circle (2.5pt) node[above right] {$y$};
  \draw[thick,fill=white] (2,1) circle (3.2pt);
  \node[left] at (1.85,1.25) {$z$};
  \node[below] at (2.6,0.85) {\small$J_z>0$};
  \node at (2,-3.4) {\small(b) lattice};
\end{scope}
\end{tikzpicture}
\caption{\small (a) For smooth $\phi$ and $\psi$ with $\det D(\phi,\psi)=0$, the function $\psi$ is constant on the level curve of $\phi$ through $y$. If this curve reached the level of $u$ at a point $v$, then $v$ would lie southeast of $u$, and $\psi(u)\le\psi(v)=\psi(y)$ would contradict $\psi(u)>\psi(y)$. (b) On the lattice, the path is built backward from $y$ with steps $-e_1$ and $-e_2$. A step from a vertex $w$ is possible when $J_w=0$. The path stops at a vertex $z$ with $J_z>0$, which must occur before it reaches the level of $u$.}\label{fig:level}
\end{figure}

We return to the smooth analogy to motivate the next lemma. Let $\phi$ and $\psi$ be smooth functions on $\R^2$ with $\partial_1\phi\ge0$, $\partial_1\psi\ge0$, $\partial_2\phi\le0$, and $\partial_2\psi\le0$, and suppose that $\det D(\phi,\psi)=0$ on $\R^2$. Then $\psi$ is constant along the level curves of $\phi$, 
which go up and to the right. Take two points $u$ and $y$ with $\level(u)<\level(y)$, $\phi(u)<\phi(y)$, and $\psi(u)>\psi(y)$. 
Follow the level curve of $\phi$ through $y$ backward. We claim that it cannot reach the antidiagonal level of $u$. Indeed, on each antidiagonal, both functions are nondecreasing in the southeast direction $e_1-e_2$. If the curve reached the antidiagonal level of $u$ at a point $v$, then $\phi(v)=\phi(y)>\phi(u)$ would place $v$ southeast of $u$, and $\psi(y)=\psi(v)\ge\psi(u)$, which would contradict $\psi(u)>\psi(v)$. The next lemma is a lattice version of this argument. See Figure~\ref{fig:level} for an illustration.

\begin{lemma}\label{lem:cross}
Let $\phi,\psi:\Z^2\to\R$ be nondecreasing along down-right paths. Suppose that there exist $u,y\in\Z^2$ such that $\level(u)<\level(y)$, $\phi(u)<\phi(y)$, and $\psi(u)>\psi(y)$. Then there exists $z\in\Z^2$ such that
\begin{equation}\label{eq:cross}
\phi(z-e_1)<\phi(z)\qquad\text{and}\qquad \psi(z-e_2) > \psi(z).
\end{equation}
\end{lemma}

\begin{proof}
Let $w_0=y$.  Suppose  $w_k$ has been chosen so that  
\be\label{t.aux86}\level(w_k)=\level(y)-k, \quad \phi(w_k)\ge\phi(y), \quad\text{and} \quad \psi(w_k)\le\psi(y). \ee
If \eqref{eq:cross} holds for $z=w_k$, we stop. Otherwise $\phi(w_k-e_1)=\phi(w_k)$ or $\psi(w_k-e_2)=\psi(w_k)$, since $\phi(w_k-e_1)\le\phi(w_k)$ and $\psi(w_k)\le\psi(w_k-e_2)$ by the assumed down-right monotonicity \eqref{eq:es}. In the first case let $w_{k+1}=w_k-e_1$, so that $\psi(w_{k+1})\le\psi(w_k)$. In the second case let $w_{k+1}=w_k-e_2$, so that $\phi(w_{k+1})\ge\phi(w_k)$. In both cases $w_{k+1}$ satisfies \eqref{t.aux86} with $k+1$ in place of $k$.

We argue that the construction stops before the level of $u$. By \eqref{eq:es} both $\phi$ and $\psi$ are nondecreasing from left to right along each level. If $v=w_k$ were on the level of $u$, then $\phi(v)\ge\phi(y)>\phi(u)$ would give $v\succ u$, and $\psi(v)\le\psi(y)<\psi(u)$ would give $v\prec u$. So the construction stops at a vertex $z=w_k$ with $\level(z)>\level(u)$, and $z$ satisfies \eqref{eq:cross}.
\end{proof}

\begin{corollary}\label{cor:geo}
Let $B_1\preceq B_2\preceq B_3$ be $\w$-recovering cocycles, and suppose that
\begin{equation}\label{eq:J-zero}
J_z(B_1,B_2,B_3)=0\qquad\text{for all }z\in\Z^2 .
\end{equation}
Then every finite or semi-infinite $B_2$-geodesic is a $B_1$-geodesic or a $B_3$-geodesic.
\end{corollary}

\begin{proof}
Let $\pi$ be a $B_2$-geodesic out of a vertex $u$, and suppose that it is neither a $B_1$-geodesic nor a $B_3$-geodesic. Then there exists a vertex $y\ne u$ of $\pi$ such that the segment $\pi_{u:y}$ is neither a $B_1$-geodesic nor a $B_3$-geodesic. By the definition of a cocycle geodesic in \eqref{eq:calibration}, $B_2(u,y)=\pawgt(\pi_{u:y})$  while $B_1(u,y)>\pawgt(\pi_{u:y})$ and $B_3(u,y)>\pawgt(\pi_{u:y})$. With $\phi$ and $\psi$ as in \eqref{eq:phipsi}, this says that $\phi(y)-\phi(u)=B_1(u,y)-B_2(u,y)>0$ and $\psi(u)-\psi(y)=B_3(u,y)-B_2(u,y)>0$. Since $\level(u)<\level(y)$, Lemma~\ref{lem:cross} gives a $z$ satisfying \eqref{eq:cross}, and then $J_z(B_1,B_2,B_3)>0$ by \eqref{eq:J-phipsi}, contradicting \eqref{eq:J-zero}.
\end{proof}

\section{All semi-infinite  geodesics are Busemann geodesics}
\label{sec:pf-main}

\subsection{Preliminaries}\label{sub:prelim}
Fix a countable dense subset $\Uz$ of $\ri\Uset$. By Theorem~\ref{thm:fixed}, Theorem~\ref{thm:bus}\ref{bus:coc}, the last statement of Theorem~\ref{thm:bus}, and the ergodic theorem, the following two properties hold almost surely, for all $\zeta\in\Uz$ and $i\in\{1,2\}$:
\begin{equation}\label{eq:erg}
B^{\zeta-}(\w)=B^{\zeta+}(\w)\qquad\text{and}\qquad\lim_{n\to\infty}n^{-1}B^{\zeta+}(\w,0,ne_i)=\nabla g(\zeta)\cdot e_i=-\tiltof{\zeta}\cdot e_i.
\end{equation}
For the limit, note that $B^{\zeta+}(\w,0,ne_i)=\sum_{j=0}^{n-1}B^{\zeta+}(T_{je_i}\w,0,e_i)$ for $\w\in\Omega_1$, that $\P$ is ergodic under the shift $T_{e_i}$, and that $B^{\zeta+}(0,e_i)$ is integrable with mean $\nabla g(\zeta)\cdot e_i$ by \eqref{eq:mean}. Let $\Omega_1'$ be the set of $\w\in\Omega_1$ such that the first property in \eqref{eq:erg} holds for all $\zeta\in\Uz$.  It is a shift-invariant event of full probability, by the shift-covariance in Theorem~\ref{thm:bus}\ref{bus:coc}. For $\w\in\Omega_1'$ and $\zeta\in\Uz$ we write $B^\zeta(\w)=B^{\zeta\pm}(\w)$.

The next lemma says that the Busemann functions of the geodesics that are directed into the same $g$-face are totally ordered. 

\begin{lemma}\label{lem:A-order}
Fix $\w\in\Omega_1$ and $\xi\in\ri\Uset$. Let $\pi$ and $\pi'$ be two $\Uset_\xi$-directed semi-infinite geodesics out of arbitrary initial vertices. Then $\Busgeo_\pi\preceq\Busgeo_{\pi'}$ or $\Busgeo_{\pi'}\preceq\Busgeo_\pi$.
\end{lemma}

\begin{proof}
By
Lemma~\ref{lem:crossing},
if $v\preceq v'$   and both $x+e_1+e_2\le v$ and $x+e_1+e_2\le v'$, then
\begin{equation}\label{eq:crossing}
\Lpp_{x,v}-\Lpp_{x+e_1,v}\ge\Lpp_{x,v'}-\Lpp_{x+e_1,v'}\qquad\text{and}\qquad\Lpp_{x,v}-\Lpp_{x+e_2,v}\le\Lpp_{x,v'}-\Lpp_{x+e_2,v'} .
\end{equation}
For each $n$ the vertices $\pi_n$ and $\pi'_n$ are on the same level, so $\pi_n\preceq\pi'_n$ or $\pi'_n\preceq\pi_n$. Hence at least one of the sets $\{n:\pi_n\preceq\pi'_n\}$ and $\{n:\pi'_n\preceq\pi_n\}$ is infinite. Suppose that the first one is. Both coordinates of $\pi_n$ and of $\pi'_n$ tend to infinity, because $\Uset_\xi$ is a closed subset of $\ri\Uset$. Let $x\in\Z^2$, apply \eqref{eq:crossing} with $v=\pi_n$ and $v'=\pi'_n$, and let $n\to\infty$ along the first set. By \eqref{eq:Api}, $\Busgeo_\pi(x,x+e_1)\ge\Busgeo_{\pi'}(x,x+e_1)$ and $\Busgeo_\pi(x,x+e_2)\le\Busgeo_{\pi'}(x,x+e_2)$. So $\Busgeo_\pi\preceq\Busgeo_{\pi'}$. If the second set is infinite, then $\Busgeo_{\pi'}\preceq\Busgeo_\pi$ in the same way.
\end{proof}

For cocycles $B_1$ and $B_2$ and $n\in\N$ let
\begin{equation}\label{eq:Sn}
S_n(B_1,B_2)=\bigl(B_1(0,ne_1)-B_2(0,ne_1)\bigr)+\bigl(B_2(0,ne_2)-B_1(0,ne_2)\bigr).
\end{equation}
By \eqref{eq:order-B}, $S_n(B_1,B_2)\ge0$ if $B_1\preceq B_2$, and $S_n(B_1,B_3)=S_n(B_1,B_2)+S_n(B_2,B_3)$ for all cocycles $B_1$, $B_2$, and $B_3$. In the notation of \eqref{eq:phipsi}, $\phi(ne_1)-\phi(ne_2)=S_n(B_1,B_2)$ and $\psi(ne_1)-\psi(ne_2)=S_n(B_2,B_3)$. So for $\w$-recovering cocycles $B_1\preceq B_2\preceq B_3$, \eqref{eq:circ-bd} reads
\begin{equation}\label{eq:circ-S}
\sum_{z\tsp\in\tsp\{1,\dotsc,n\}^2}J_z(B_1,B_2,B_3)\le S_n(B_1,B_2)\,S_n(B_2,B_3).
\end{equation}
Let $\zeta',\zeta''\in\Uz$ be such that $\tiltof{\zeta'}\prec\tiltof{\zeta''}$. Then $\tiltof{\zeta'}\cdot e_1<\tiltof{\zeta''}\cdot e_1$ and $\tiltof{\zeta'}\cdot e_2>\tiltof{\zeta''}\cdot e_2$ by Lemma~\ref{lem:faces}\ref{faces:mono}. So the limit in \eqref{eq:erg} and the definition of $\tiltof{\zeta}$ in \eqref{eq:face} give, almost surely,
\begin{equation}\label{eq:S-lim}
\lim_{n\to\infty}n^{-1}S_n\bigl(B^{\zeta'},B^{\zeta''}\bigr)
=(-\tiltof{\zeta'}+\tiltof{\zeta''})\cdot e_1+(-\tiltof{\zeta''}+\tiltof{\zeta'})\cdot e_2
=\abs{\tiltof{\zeta''}-\tiltof{\zeta'}}_1 .
\end{equation}

\subsection{A shift-covariant countable dense family of geodesics}\label{sub:family}
The quantity $J_z$ is shown to vanish through a stationarity argument. For this purpose we construct a countable family  of geodesics selected in a measurable and shift-covariant way.  

 Fix $\w\in\Omega$. Let $u\in\Z^2$ and let $\sigma$ be a finite admissible path out of $u$. We say that $\sigma$ is \emph{extendable} in the environment $\w$ if it is an initial segment of some element of $\Geo_u^\w$.  For an extendable $\sigma$, let $\pi^{u,\sigma}=\pi^{u,\sigma}(\w)$ be the rightmost element of $\Geo_u^\w$ whose initial segment is $\sigma$. By Lemma~\ref{lem:family}\ref{fam:geo} below, it exists and it is the path $\tau_{u:\infty}$ constructed as follows. Let $m$ be the level of the last vertex of $\sigma$, and let $\tau_{u:m}=\sigma$. Suppose that an extendable path $\tau_{u:n}$ with $n\ge m$ has been constructed. If the path that consists of $\tau_{u:n}$ and $\tau_n+e_1$ is extendable, let $\tau_{n+1}=\tau_n+e_1$. Otherwise let $\tau_{n+1}=\tau_n+e_2$, and then $\tau_{u:n+1}$ is extendable because $\tau_{u:n}$ is. 

Let
\begin{equation}\label{eq:family}
\cC(\w)=\bigl\{\pi^{u,\sigma}(\w):\ u\in\Z^2,\ \sigma\text{ is an extendable finite admissible path out of }u\bigr\}.
\end{equation}
For a path $\sigma$ and $z\in\Z^2$, $\sigma+z$ denotes the translate of $\sigma$ by $z$.

\begin{lemma}\label{lem:family}
Let $u\in\Z^2$ and let $\sigma$ be a finite admissible path out of $u$.
\begin{enumerate} [label={\rm(\alph*)}, ref={\rm(\alph*)}] \itemsep=3pt
\item\label{fam:geo}   If $\sigma$ is extendable in the environment $\w$, then $\tau_{u:\infty}$ is the rightmost element of $\Geo_u^\w$ whose initial segment is $\sigma$. In particular, $\pi^{u,\sigma}(\w)$ is well defined and equals $\tau_{u:\infty}$.
\item\label{fam:meas} The set of $\w$ in which $\sigma$ is extendable is an event, and for every level $n$ the vertex $\pi^{u,\sigma}_n(\w)$ is a measurable function of $\w$ on this event.
\item\label{fam:cov} For $z\in\Z^2$, $\sigma+z$ is extendable in the environment $\w$ if and only if $\sigma$ is extendable in the environment $T_z\w$, and then $\pi^{u+z,\sigma+z}(\w)=z+\pi^{u,\sigma}(T_z\w)$.
\end{enumerate}
\end{lemma}

\begin{proof}
\ref{fam:geo} Every $\tau_{u:n}$ is extendable, so every finite segment of $\tau_{u:\infty}$ is a segment of a semi-infinite geodesic, hence a geodesic. So $\tau_{u:\infty}\in\Geo_u^\w$, and its initial segment is $\sigma$. Let $\gamma\in\Geo_u^\w$ have the initial segment $\sigma$, and suppose that $\gamma$ is strictly to the right of $\tau$ on some level. Then there is a common vertex $w=\tau_n=\gamma_n$ with $n\ge m$ from which $\gamma$ takes the step $e_1$ and $\tau$ the step $e_2$. The segments $\tau_{u:w}$ and $\gamma_{u:w}$ both have weight $\Lpp_{u,w}$, so $\tau_{u:w}$ followed by $\gamma_{w:\infty}$ is a semi-infinite geodesic. Hence the path that consists of $\tau_{u:n}$ and $w+e_1$ is extendable, which contradicts the choice of $\tau_{n+1}$.

\smallskip
\ref{fam:meas} The path $\sigma$ is extendable if and only if for every level $n\ge m$ some geodesic from $u$ to a vertex of level $n$ has the initial segment $\sigma$. The condition is necessary. Conversely, let $\gamma^{(n)}$ be such a geodesic for each $n\ge m$. There are finitely many admissible paths from $u$ to each level, so along a diagonal subsequence the vertex $\gamma^{(n)}_k$ is eventually constant for every level $k$. The limiting semi-infinite admissible path has the initial segment $\sigma$, and each of its initial segments is an initial segment of some $\gamma^{(n)}$, hence a geodesic. So it is a semi-infinite geodesic. Each condition above is determined by finitely many weights, so extendability is an event. By the construction, $\pi^{u,\sigma}_n$ is determined by the extendability of finitely many paths, so it is measurable.

\smallskip
\ref{fam:cov} This follows from $\Lpp_{x,y}(T_z\w)=\Lpp_{x+z,y+z}(\w)$.
\end{proof}

The next proposition is the crux of the argument. To motivate it, we return to the smooth setting. 
Take three smooth potentials on the plane: $b_-$ and $b_+$, representing the left and right Busemann functions at $\xi$, and $b_\pi$, which lies between them and represents the Busemann function of a geodesic $\pi$. Let $\phi=b_--b_\pi$, $\psi=b_\pi-b_+$, and consider $F=(\phi,\psi):\R^2\to\R^2$. Assume, as the recovery property ensures on the lattice, that $-\det DF\ge0$. Since $g$ is differentiable at $\xi$, we are looking at the situation where $b_-$ and $b_+$ have the same macroscopic slope $\nabla g(\xi)$. Since $b_\pi$ lies between them, $\phi$ and $\psi$ grow sublinearly as $|x|\to\infty$. 
Both are nondecreasing along down-right paths, so $F$ maps the square $[0,n]^2$ into a rectangle with sides $o(n)$ as noted after \eqref{eq:green-bd}. By \eqref{eq:green-bd}, the integral of $-\det DF$ over the square is at most the area $o(n^2)$ of that rectangle. So the average of $-\det DF$ over large squares tends to zero. 
A smooth nonnegative stationary field whose averages over large squares vanish is itself zero by the ergodic theorem. 

Since $\xi$ is random, the ergodic theorem cannot be applied at $\xi$. The proof uses instead deterministic directions on either side of $\xi$ with nearly equal slopes. Because the limit shape is differentiable, the resulting bound is quadratic in the difference of these slopes, which makes the error vanish as they approach each other.

\begin{proposition}\label{pr:nocharge}
Assume \ref{A1}--\ref{A3}. For $\P$-almost every $\w\in\Omega_1'$ the following holds. For every nontrivial $\pi\in\cC(\w)$, with $\xi\in\ri\Uset$ such that $\pi$ is $\Uset_\xi$-directed,
\begin{equation}\label{eq:nocharge}
J_z\bigl(B^{\xi-}(\w),\Busgeo_\pi,B^{\xi+}(\w)\bigr)=0\qquad\text{for all }z\in\Z^2 .
\end{equation}
\end{proposition}

\begin{proof}
By Theorem~\ref{thm:bus}\ref{bus:dir}, every nontrivial $\pi\in\cC(\w)$ is $\Uset_\xi$-directed for some $\xi\in\ri\Uset$. By \eqref{eq:face-const} and \eqref{eq:bus-cont}, the cocycles $B^{\xi\pm}(\w)$ are the same for all choices of $\xi$ in the $g$-face $\Uset_\xi$. By \eqref{eq:sandwich}, $B^{\xi-}(\w)\preceq\Busgeo_\pi\preceq B^{\xi+}(\w)$, so $J_z$ in \eqref{eq:nocharge} is defined.

Fix $\zeta_1,\zeta_2\in\Uz$ 
with $\tiltof{\zeta_1}\prec\tiltof{\zeta_2}$ and a rational $\delta>0$. Let $\w\in\Omega_1'$. A vertex $z\in\Z^2$ is \emph{marked} in the environment $\w$ if there exist a nontrivial $\pi\in\cC(\w)$ and $\xi\in\ri\Uset$ such that $\pi$ is $\Uset_\xi$-directed,
\begin{equation}\label{eq:mark}
\tiltof{\zeta_1}\prec\tiltof{\xi}\prec\tiltof{\zeta_2},\qquad\text{and}\qquad J_z\bigl(B^{\xi-}(\w),\Busgeo_\pi,B^{\xi+}(\w)\bigr)>\delta .
\end{equation}
Such a geodesic $\pi$ is a \emph{witness} for $z$. Let $M_z^{\zeta_1,\zeta_2}$ be the event on which $z$ is marked.


By Lemma~\ref{lem:family}\ref{fam:cov} and Theorem~\ref{thm:bus}\ref{bus:coc}, $z$ is marked in the environment $\w$ if and only if the origin is marked in the environment $T_z\w$. Hence
\begin{equation}\label{eq:mark-stat}
\P\bigl(M_z^{\zeta_1,\zeta_2}\bigr)=\P\bigl(M_0^{\zeta_1,\zeta_2}\bigr)\qquad\text{for all }z\in\Z^2 .
\end{equation}

It suffices to show that $\P\bigl(M_0^{\zeta_1,\zeta_2}\bigr)=0$ for all $\zeta_1$, $\zeta_2$, and $\delta$ as above. Indeed, then $\P\bigl(M_z^{\zeta_1,\zeta_2}\bigr)=0$ for all $z\in\Z^2$ by \eqref{eq:mark-stat}, and there are countably many choices of $z$, $\zeta_1$, $\zeta_2$, and $\delta$. So for $\P$-almost every $\w\in\Omega_1'$, no vertex is marked for any of these choices. Let $\w$ be such an environment, and let $\pi\in\cC(\w)$ be nontrivial and $\Uset_\xi$-directed. By \eqref{eq:face-ends} and the density of $\Uz$ there exist $\zeta_1,\zeta_2\in\Uz$ with $\zeta_1\prec\underline\xi$ and $\overline\xi\prec\zeta_2$, and then $\tiltof{\zeta_1}\prec\tiltof{\xi}\prec\tiltof{\zeta_2}$ by Lemma~\ref{lem:faces}\ref{faces:face}. Since $\pi$ is not a witness for any vertex $z$ and any rational $\delta>0$, \eqref{eq:nocharge} holds.

To begin the proof of $\P\bigl(M_0^{\zeta_1,\zeta_2}\bigr)=0$, 
we claim that for every $\w\in\Omega_1'$ and $n\in\N$,
\begin{equation}\label{eq:count}
\delta\cdot\#\bigl\{z\in\{1,\dotsc,n\}^2:\ z\text{ is marked}\bigr\}\le S_n\bigl(B^{\zeta_1}(\w),B^{\zeta_2}(\w)\bigr)^2 .
\end{equation}

To prove \eqref{eq:count}, choose a witness $\pi_z$ for each marked $z\in\{1,\dotsc,n\}^2$.    These witnesses are directed into at most $n^2$ distinct $g$-faces. Consider one of them, $\Uset_\xi$. By Lemma~\ref{lem:A-order} and \eqref{eq:sandwich}, the Busemann functions of the witnesses  directed into $\Uset_\xi$ can be listed as part of a \emph{chain}, that is, a finite $\preceq$-nondecreasing sequence of recovering cocycles,
\begin{equation}\label{eq:chain}
B^{\xi-}(\w)=B_0\preceq B_1\preceq\dotsm\preceq B_r=B^{\xi+}(\w).
\end{equation} For $1\le i\le r$ let $\phi_i=b_{B_{i-1}}-b_{B_i}$, and for $0\le i\le r$ let $\psi_i=b_{B_i}-b_{B_r}$. These functions are nondecreasing along down-right paths. Let $z$ be a marked vertex whose witness is directed into $\Uset_\xi$ and has the Busemann function $B_l$. Then $b_{B_0}-b_{B_l}=\sum_{i=1}^l\phi_i$ and $b_{B_l}-b_{B_r}=\sum_{j=l+1}^r\phi_j$. 
By \eqref{eq:phipsi} and \eqref{eq:J-phipsi}, $J_z(B_0,B_l,B_r)$ is bilinear in these two differences, and by \eqref{eq:es} all the terms in the expansion below are nonnegative. 
Hence 
\[
\delta<J_z(B_0,B_l,B_r)=\sum_{1\le i\le l<j\le r}\!\!\!\!\!\bigl(\phi_i(z)-\phi_i(z-e_1)\bigr)\bigl(\phi_j(z-e_2)-\phi_j(z)\bigr)\le\sum_{i=1}^{r-1}J_z(B_{i-1},B_i,B_r),
\]
where the last step adds the nonnegative terms with $i<j$ that are missing and uses $\sum_{j=i+1}^r\phi_j=\psi_i$ and \eqref{eq:phipsi}--\eqref{eq:J-phipsi}.
%
Summing over the marked vertices in $\{1,\dotsc,n\}^2$ whose witnesses are directed into $\Uset_\xi$, extending the sum to all $z\in\{1,\dotsc,n\}^2$, which adds only nonnegative terms by \eqref{Jz>0}, then applying \eqref{eq:circ-S} to each triple $B_{i-1}\preceq B_i\preceq B_r$, we get 
\begin{equation}\label{eq:count-face}
\begin{aligned}
&\delta\cdot\#\bigl\{\text{marked $z\in\{1,\dotsc,n\}^2$ whose witness is directed into $\Uset_\xi$}\bigr\}\\
&\qquad\qquad\le\sum_{i=1}^{r-1}S_n(B_{i-1},B_i)\,S_n(B_i,B_r)\le S_n(B_0,B_r)^2=S_n(B^{\xi-}(\w),B^{\xi+}(\w))^2 .
\end{aligned}
\end{equation}
The last inequality holds because $S_n$ is nonnegative and additive along the chain in \eqref{eq:chain}. 

Finally we add over the finitely many $g$-faces that occur. They are distinct, and by \eqref{eq:mark} each of them lies strictly between the $g$-faces of $\zeta_1$ and $\zeta_2$. So by Theorem~\ref{thm:bus}\ref{bus:mono}, the cocycle $B^{\zeta_1}(\w)$, the pairs $B^{\xi-}(\w)\preceq B^{\xi+}(\w)$ of these $g$-faces in increasing order, and the cocycle $B^{\zeta_2}(\w)$ form a chain. Hence the sum of $S_n(B^{\xi-}(\w),B^{\xi+}(\w))$ over these $g$-faces is at most $S_n(B^{\zeta_1}(\w),B^{\zeta_2}(\w))$, and the sum of the squares is at most the square of the sum. This proves \eqref{eq:count}.

By \eqref{eq:mark-stat}, the expected number of marked vertices in $\{1,\dotsc,n\}^2$ is $n^2\tsp\P\bigl(M_0^{\zeta_1,\zeta_2}\bigr)$. The number of marked vertices in this box is at most $n^2$, and by \eqref{eq:count} it is at most $\delta^{-1}S_n(B^{\zeta_1},B^{\zeta_2})^2$. Hence
\[
\P\bigl(M_0^{\zeta_1,\zeta_2}\bigr)\le\E\Bigl[1\wedge\delta^{-1}\bigl(n^{-1}S_n(B^{\zeta_1},B^{\zeta_2})\bigr)^2\Bigr].
\]
Let $n\to\infty$. By \eqref{eq:S-lim} and bounded convergence,
\begin{equation}\label{eq:expect}
\P\bigl(M_0^{\zeta_1,\zeta_2}\bigr)\le\delta^{-1}\abs{\tiltof{\zeta_2}-\tiltof{\zeta_1}}_1^2\qquad\text{for all $\zeta_1,\zeta_2\in\Uz$ with $\tiltof{\zeta_1}\prec\tiltof{\zeta_2}$.}
\end{equation}

This bound is quadratic in the difference of the tilts, and it improves under subdivision. Let $\e>0$. By Lemma~\ref{lem:faces}\ref{faces:mono}, the map $\zeta\mapsto\tiltof{\zeta}$ is uniformly continuous on the segment $[\zeta_1,\zeta_2]$, and $\Uz$ is dense in it. So there exist $N\ge2$ and directions $\zeta_1=\eta_0\prec\eta_1\prec\dotsm\prec\eta_N=\zeta_2$ in $\Uz$ such that
\begin{equation}\label{eq:chain-eta}
\tiltof{\eta_{j-1}}\prec\tiltof{\eta_j}\qquad\text{and}\qquad\abs{\tiltof{\eta_j}-\tiltof{\eta_{j-1}}}_1\le\e\qquad\text{for }1\le j\le N.
\end{equation}
Suppose that the origin is marked for the pair $(\zeta_1,\zeta_2)$, with a witness that is directed into $\Uset_\xi$. By \eqref{eq:mark} and \eqref{eq:chain-eta} there exists an index $0\le a\le N-2$ such that $\tiltof{\eta_a}\prec\tiltof{\xi}\prec\tiltof{\eta_{a+2}}$.
Then the origin is marked for the pair $(\eta_a,\eta_{a+2})$, that is, with this pair in place of $(\zeta_1,\zeta_2)$ in \eqref{eq:mark}, with the same witness. Hence, by \eqref{eq:expect} for these pairs,
\[
\P\bigl(M_0^{\zeta_1,\zeta_2}\bigr)\le\sum_{a=0}^{N-2}\P\bigl(M_0^{\eta_a,\eta_{a+2}}\bigr)\le\delta^{-1}\sum_{a=0}^{N-2}\abs{\tiltof{\eta_{a+2}}-\tiltof{\eta_a}}_1^2\le4\e\tsp\delta^{-1}\abs{\tiltof{\zeta_2}-\tiltof{\zeta_1}}_1 .
\]
The last step holds because the tilts $\tiltof{\eta_j}$ are increasing in the southeast order, so that $\abs{\tiltof{\eta_b}-\tiltof{\eta_a}}_1=\sum_{j=a+1}^b\abs{\tiltof{\eta_j}-\tiltof{\eta_{j-1}}}_1$ for $a<b$. Thus each term $\abs{\tiltof{\eta_{a+2}}-\tiltof{\eta_a}}_1$ is at most $2\e$, and the sum of these terms is at most $2\abs{\tiltof{\zeta_2}-\tiltof{\zeta_1}}_1$. Letting $\e\to0$ gives $\P\bigl(M_0^{\zeta_1,\zeta_2}\bigr)=0$, which completes the proof. 
\end{proof}

\subsection{Proof of Theorem~\ref{thm:main}}\label{sub:pf-main}
Let $\Omega_1''\subset\Omega_1'$ be an event of full probability on which the conclusion of Proposition~\ref{pr:nocharge} holds, and let $\Omega_2=\bigcap_{z\tsp\in\tsp\Z^2}T_z^{-1}\Omega_1''$. Then $\Omega_2\subset\Omega_1$ is a shift-invariant event of full probability. Let $\w\in\Omega_2$. The proof has two steps. Step~1 proves  Theorem~\ref{thm:main} for geodesics in $\cC(\w)$, and Step~2 for all geodesics.

\medskip
\emph{Step 1.} Let $\pi\in\cC(\w)$ be nontrivial, and let $\xi\in\ri\Uset$ be such that $\pi$ is $\Uset_\xi$-directed. By Theorem~\ref{thm:bus}\ref{bus:A}, $\pi$ is an $\Busgeo_\pi$-geodesic and $B^{\xi-}(\w)\preceq\Busgeo_\pi\preceq B^{\xi+}(\w)$. By \eqref{eq:nocharge} and Corollary~\ref{cor:geo}, $\pi$ is a $B^{\xi-}(\w)$-geodesic or a $B^{\xi+}(\w)$-geodesic.

\medskip
\emph{Step 2.} Let $\xi\in\ri\Uset$ and let $\pi$ be a $\Uset_\xi$-directed semi-infinite geodesic out of a vertex $u$. Both coordinates of $\pi_n$ tend to infinity, so there exists a level $m_0$ such that $\pi_{u:m_0}$ contains steps of both kinds. For $m\ge m_0$ the segment $\pi_{u:m}$ is extendable, and $\pi^{(m)}=\pi^{u,\pi_{u:m}}$ is a nontrivial element of $\cC(\w)$ with the initial segment $\pi_{u:m}$.   By Theorem~\ref{thm:bus}\ref{bus:dir} and Step~1, there exist $\xi_m\in\ri\Uset$ and a sign $\sigg_m$ such that $\pi^{(m)}$ is a $B^{\xi_m\sig_m}(\w)$-geodesic. In particular,   
\begin{equation}\label{eq:Pm}
 \text{the finite geodesic }  
\pi_{u:m'}\text{ is a $B^{\xi_m\sig_m}(\w)$-geodesic for all }m_0\le m'\le m.
\end{equation}

Pass to a subsequence of $m$ along which $\sigg_m$ is a constant sign $\sigg$ and $\xi_m$ is monotone in the southeast order, with limit $\xi'\in\Uset$.  We claim that $\xi'\in\ri\Uset$. Let $x$ be a vertex on $\pi_{u:m_0}$ from which $\pi$ takes the step $e_2$. By \eqref{eq:Pm}, $B^{\xi_m\sig}(\w,x,x+e_2)=\w_x$ for all $m$ in the subsequence. By the second limit in \eqref{eq:axes} of Theorem~\ref{thm:bus}\ref{bus:axes}, with $i=1$, $\xi'\ne e_1$. In the same way, a vertex on $\pi_{u:m_0}$ from which $\pi$ takes the step $e_1$ and the second limit in \eqref{eq:axes} with $i=2$ show that $\xi'\ne e_2$. So $\xi'\in\ri\Uset$.

We show that $\pi$ is a $B^{\xi'\sig'}(\w)$-geodesic for a sign $\sigg'$. There are two cases. 

\textit{Case 1}: $\xi_m\in\Uset_{\xi'}$ for infinitely many $m$ in the subsequence.  Then $B^{\xi_m\sig}(\w)=B^{\xi'\sig}(\w)$ for these $m$, by Theorem~\ref{thm:bus}\ref{bus:mono}, and \eqref{eq:Pm} shows that every $\pi_{u:m'}$ is a $B^{\xi'\sig}(\w)$-geodesic. 

\textit{Case 2}: $\xi_m\notin\Uset_{\xi'}$ for all large $m$ in the subsequence. Suppose that $\xi'\preceq\xi_m$ for all $m$ in the subsequence. Then $\overline{\xi'}\prec\xi_m$ for large $m$ and $\xi_m\to\xi'$, so $\overline{\xi'}=\xi'$, and $B^{\xi_m\sig}(\w,x,y)\to B^{\xi'+}(\w,x,y)$ for all $x,y\in\Z^2$ by Theorem~\ref{thm:bus}\ref{bus:cont}. Letting $m\to\infty$ in \eqref{eq:Pm} with $m'$ fixed shows that every $\pi_{u:m'}$ is a $B^{\xi'+}(\w)$-geodesic. If $\xi_m\preceq\xi'$ for all $m$ in the subsequence, the same argument gives that every $\pi_{u:m'}$ is a $B^{\xi'-}(\w)$-geodesic.

Thus in  all cases $\pi$ is a $B^{\xi'\sig'}(\w)$-geodesic for a sign $\sigg'$.

By Theorem~\ref{thm:bus}\ref{bus:geo}, $\pi$ is $\Uset_{\xi'}$-directed.  Step 2 began with the assumption that $\pi$ is $\Uset_\xi$-directed.  So these two $g$-faces have a common point and hence are equal, by Lemma \ref{lem:faces}. Then $B^{\xi'\sig'}(\w)=B^{\xi\sig'}(\w)$ by \eqref{eq:face-const} in Theorem~\ref{thm:bus}\ref{bus:mono}. We conclude that  $\pi$ is a $B^{\xi\sig'}(\w)$-geodesic.
\qed

\section{Geodesic multiplicity}\label{sec:pf-two}
We next begin work toward the proofs of Theorem~\ref{thm:two} and Corollary~\ref{cor:dir}.

\subsection{Ties at random directions}\label{sub:ties}
\begin{figure}[ht]
\centering
\begin{tikzpicture}[scale=1.7,>={Stealth[length=5pt,width=5pt,inset=1.9pt,line width=0pt]}]
  \clip (-2.3,-0.55) rectangle (4.45,2.5);
  \fill[gray!18] (-0.5,2.5) -- (2.55,-0.55) -- (4.45,-0.55) -- (4.45,2.5) -- cycle;
  \foreach \a/\b in {{(0,0)}/{(1,0)},{(0,0)}/{(0,1)},{(1,0)}/{(2,0)},{(1,0)}/{(1,1)},{(0,1)}/{(1,1)},{(0,1)}/{(0,2)}} \draw[gray!60] \a -- \b;
  \foreach \a/\b in {{(2,0)}/{(2,1)},{(1,1)}/{(2,1)},{(1,1)}/{(1,2)},{(0,2)}/{(1,2)}} \draw[gray!70!black,->,shorten >=2pt,shorten <=3pt] \a -- \b;
  \draw[very thick,->,shorten >=4.5pt,shorten <=4.5pt] (1,0) -- (0,1);
  \draw[thick,dashed,->,shorten >=3.5pt,shorten <=3.5pt] (2,0) -- (1,1);
  \draw[thick,dashed,->,shorten >=3.5pt,shorten <=3.5pt] (1,1) -- (0,2);
  \foreach \p in {(0,0),(2,0),(1,1),(0,2)} \fill \p circle (1.1pt);
  \foreach \p in {(2,1),(1,2)} \fill[gray!70!black] \p circle (0.8pt);
  \foreach \p in {(1,0),(0,1)} {\fill \p circle (1.1pt); \draw[thick] \p circle (3.2pt);}
  \node[below left=1pt] at (0,0) {\small$x$};
  \node[below=4pt] at (1,0) {\small$\w_{x+e_1}$};
  \node[left=4pt] at (0,1) {\small$\w_{x+e_2}$};
  \node[below=2pt] at (2,0) {\small$x+2e_1$};
  \node[left=2pt] at (0,2) {\small$x+2e_2$};
  \node[left=5pt] at (0,0.5) {\small$B(x+e_1,x+e_2)$};
  \node[right=5pt] at (2,0.5) {\small$B(x+2e_1,x+e_1+e_2)^+$};
  \node[right=5pt] at (1,1.5) {\small$B(x+e_1+e_2,x+2e_2)^-$};
  \begin{scope}[gray!65,line width=0.5pt,>={Stealth[length=3.5pt,width=3.2pt,inset=1.2pt]}]
    \draw[->] (2.08,0.5) -- (1.55,0.5);
    \draw[->] (1.08,1.5) -- (0.55,1.5);
    \draw[->] (-0.08,0.5) -- (0.45,0.5);
  \end{scope}
\end{tikzpicture}
\caption{\small The recursion in \eqref{eq:rec}. The increment $B(x+e_1,x+e_2)$ (solid arrow) is the difference of the weights at the two circled vertices plus a function of the increments of $B$ between neighboring vertices of level $\level(x)+2$ (dashed arrows). These are differences of the increments of $B$ on the north and east edges out of the vertices of level $\level(x)+2$ (thin arrows), which lie in the shaded region. }\label{fig:rec}
\end{figure}
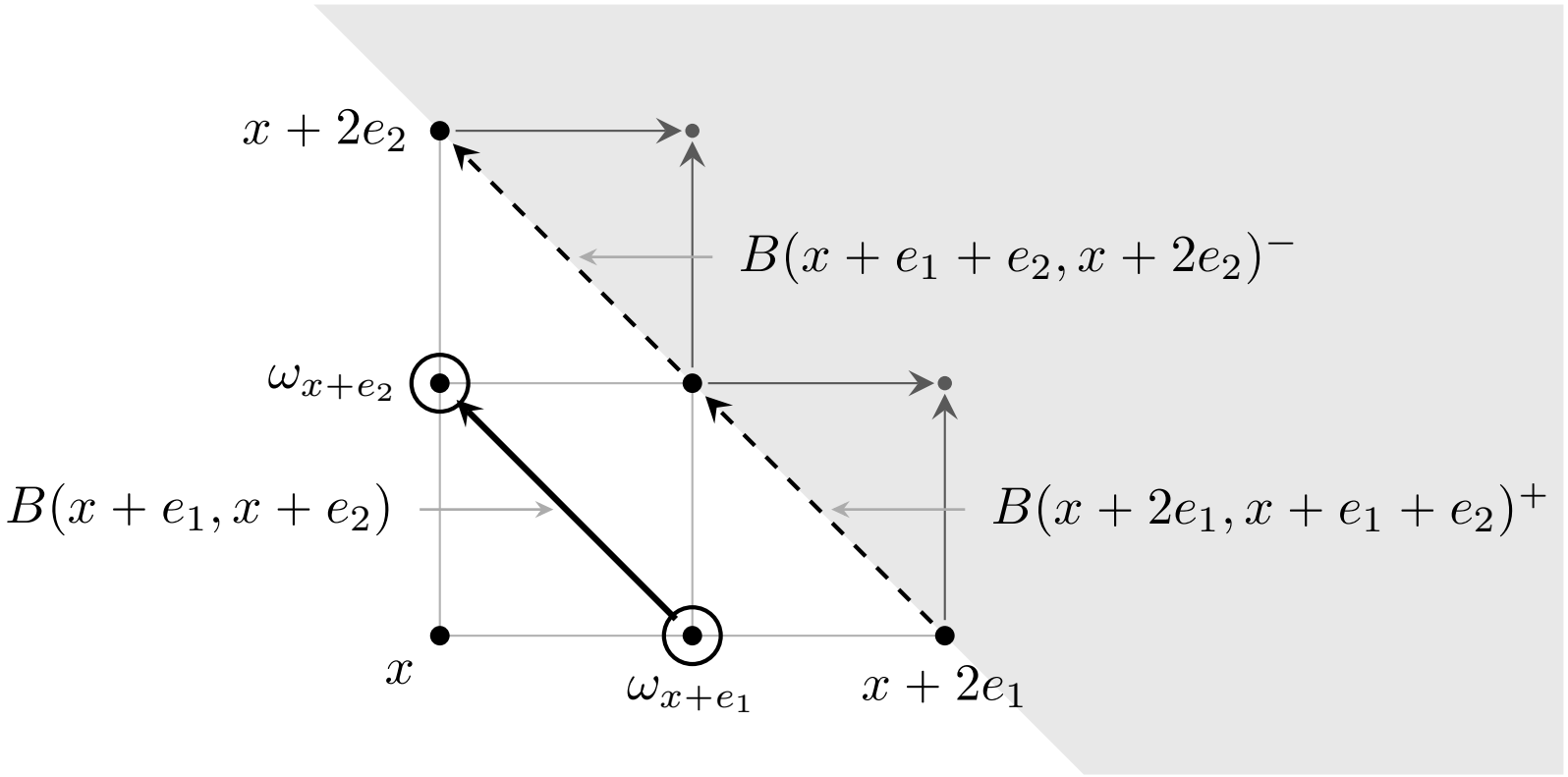

We begin with a deterministic recursion for the increment $B(x+e_1,x+e_2)$ of \eqref{eq:F}, which decides whether $B$ has a tie at $x$. See Figure~\ref{fig:rec}.  

\begin{lemma}\label{lem:rec}
Let $B$ be an $\w$-recovering cocycle.
\begin{enumerate} [label={\rm(\alph*)}, ref={\rm(\alph*)}] \itemsep=3pt
\item\label{rec:F} For every $x\in\Z^2$,
\begin{equation}\label{eq:rec}
B(x+e_1,x+e_2)=\w_{x+e_1}-\w_{x+e_2}+B(x+2e_1,x+e_1+e_2)^+-B(x+e_1+e_2,x+2e_2)^- .
\end{equation}
\item\label{rec:det} Let $B'$ be another $\w$-recovering cocycle and let $m\in\Z$. If $B(y,y+e_i)=B'(y,y+e_i)$ for all $y\in\Z^2$ with $\level(y)\ge m$ and $i\in\{1,2\}$, then $B=B'$.
\end{enumerate}
\end{lemma}

\begin{proof}
\ref{rec:F} By the cocycle property, $B(x+e_1,x+e_2)=B(x+e_1,x+e_1+e_2)-B(x+e_2,x+e_1+e_2)$. By \eqref{eq:F-inc} at the vertices $x+e_1$ and $x+e_2$,
\begin{align*}
B(x+e_1,x+e_1+e_2)&=\w_{x+e_1}+B(x+2e_1,x+e_1+e_2)^+\qquad\text{and}\\
B(x+e_2,x+e_1+e_2)&=\w_{x+e_2}+B(x+e_1+e_2,x+2e_2)^- .
\end{align*}

\smallskip
\ref{rec:det} For a vertex $y$, $B(y+e_1,y+e_2)=B(y+e_1,y+e_1+e_2)-B(y+e_2,y+e_1+e_2)$ is determined by the increments of $B$ on the edges out of the vertices of level $\level(y)+1$. By \eqref{eq:F-inc}, the increments $B(y,y+e_i)$ are then determined by these increments and by $\w_y$. So if $B$ and $B'$ agree on the edges out of the vertices of the levels $m$ and above, they agree on the edges out of the vertices of level $m-1$, and by induction on all nearest-neighbor edges. Then $B=B'$ by the cocycle property.
\end{proof}

By \eqref{eq:rec}, $B(x+e_1,x+e_2)$ is the sum of $\w_{x+e_1}-\w_{x+e_2}$ and of a quantity that depends on $B$ only through its increments $B(y,y+e_1)$ and $B(y,y+e_2)$ on the north and east edges out of the vertices $y$   of level $\level(x)+2$. Recall the countable dense set $\Uz$ of directions and the event $\Omega_1'$ of Section~\ref{sub:prelim}, on which $B^{\zeta-}=B^{\zeta+}=B^\zeta$ for all $\zeta\in\Uz$. Recall also the $\sigma$-algebra $\kS_m$ in \eqref{eq:kSm}, generated by the weights on the levels $m$ and above. For the Busemann functions $B^\zeta$, $\zeta\in\Uz$, the increments above are $\kS_{\level(x)+2}$-measurable, by the Busemann limit in \eqref{eq:buslim}, and this is what the next lemma exploits.  

\begin{lemma}\label{lem:notie}
Assume that $\mu$ has no atoms. Let $x\in\Z^2$ and let $\Theta$ be a $\kS_{\level(x)+2}$-measurable random variable with values in $\Uset$. Then, almost surely, if $\Theta\in\ri\Uset$ then neither $B^{\Theta-}(\w)$ nor $B^{\Theta+}(\w)$ has a tie at $x$.
\end{lemma}

\begin{proof}
Let $m=\level(x)+2$, and for $\zeta\in\Uz$ let
\[
D^\zeta=B^\zeta(x+2e_1,x+e_1+e_2)^+-B^\zeta(x+e_1+e_2,x+2e_2)^- .
\]
This is a $\kS_m$-measurable random variable. For $\w\in\Omega_1'$ it is nondecreasing in $\zeta\in\Uz$, by Theorem~\ref{thm:bus}\ref{bus:mono} and \eqref{eq:diag-mono}. By \eqref{eq:rec} and \eqref{eq:bus-cont}, for $\w\in\Omega_1'$ and $\xi\in\ri\Uset$,
\begin{equation}\label{eq:Dpm}
\begin{aligned}
&B^{\xi\pm}(\w,x+e_1,x+e_2)=\w_{x+e_1}-\w_{x+e_2}+D^{\xi\pm},\qquad\text{where}\\
&D^{\xi+}=\inf_{\zeta\tsp\in\tsp\Uz:\,\overline\xi\prec\zeta}D^\zeta\qquad\text{and}\qquad D^{\xi-}=\sup_{\zeta\tsp\in\tsp\Uz:\,\zeta\prec\underline\xi}D^\zeta .
\end{aligned}
\end{equation}
On the event $\{\Theta\in\ri\Uset\}$, the random variables $D^{\Theta\pm}$ are $\kS_m$-measurable. The pair $(\w_{x+e_1},\w_{x+e_2})$ is independent of $\kS_m$, and $\P(\w_{x+e_1}-\w_{x+e_2}=c)=0$ for every $c\in\R$ because $\mu$ has no atoms. Hence $\P\bigl(\Theta\in\ri\Uset,\ \w_{x+e_1}-\w_{x+e_2}=-D^{\Theta\sig}\bigr)=0$ for both signs $\sigg\in\{-,+\}$. By \eqref{eq:Dpm}, this is the claim.
\end{proof}

\begin{lemma}\label{lem:jump-tie}
Assume that $\mu$ has no atoms. Then, almost surely, for every jump direction $\xi$, neither $B^{\xi-}(\w)$ nor $B^{\xi+}(\w)$ has a tie at any vertex.
\end{lemma}

\begin{proof}
Fix $x\in\Z^2$ and let $m=\level(x)+2$. We show that all the jump directions belong to a countable family of $\kS_m$-measurable random directions, and apply Lemma~\ref{lem:notie} to each of them. For $y\in\Z^2$ with $\level(y)\ge m$ and a rational number $q$ let  
\begin{align*}
\Theta_{y,1,q}&=\sup\{\zeta\in\Uz:\ B^\zeta(y,y+e_1)>q\}\qquad\text{and}\\
\Theta_{y,2,q}&=\sup\{\zeta\in\Uz:\ B^\zeta(y,y+e_2)<q\},
\end{align*}
where the suprema are taken in $\Uset$ in the southeast order, with the convention $\sup\varnothing=e_2$. These are $\kS_m$-measurable random variables with values in $\Uset$.

Let $\w\in\Omega_1'$ and $\xi\in\jumps^\w$. Then $\xi\notin\Uz$ by the definition of $\Omega_1'$ below \eqref{eq:erg}, and the $g$-face of $\xi$ is the single point $\{\xi\}$. 
By Lemma~\ref{lem:rec}\ref{rec:det}, there exist $y$ with $\level(y)\ge m$ and $i\in\{1,2\}$ such that $B^{\xi-}(\w,y,y+e_i)\ne B^{\xi+}(\w,y,y+e_i)$. Suppose that $i=1$. Then $B^{\xi-}(\w,y,y+e_1)>q>B^{\xi+}(\w,y,y+e_1)$ for a rational $q$, by \eqref{eq:order-B}. By Theorem~\ref{thm:bus}\ref{bus:mono}, for $\zeta\in\Uz$ with $\zeta\prec\xi$   we have $B^\zeta(\w,y,y+e_1)\ge B^{\xi-}(\w,y,y+e_1)>q$, and for $\zeta\in\Uz$ with $\zeta\succ\xi$ we have $B^\zeta(\w,y,y+e_1)\le B^{\xi+}(\w,y,y+e_1)<q$. Since $\Uz$ is dense, $\xi=\Theta_{y,1,q}$. If $i=2$, the same argument with the inequalities reversed gives $\xi=\Theta_{y,2,q}$ for a rational $q$.  

By Lemma~\ref{lem:notie}, almost surely, for all $y$, $i$, and $q$ as above, if $\Theta_{y,i,q}\in\ri\Uset$ then the cocycles $B^{\Theta_{y,i,q}\pm}(\w)$ have no tie at $x$. On the intersection of this event with $\Omega_1'$, for every $\xi\in\jumps^\w$ the cocycles $B^{\xi\pm}(\w)$ have no tie at $x$. Lemma~\ref{lem:jump-tie} follows by intersecting over $x\in\Z^2$.
\end{proof}

\subsection{Continuity directions}\label{sub:cont}
Assume that $\mu$ has no atoms. Recall from Remark~\ref{rk:ci} the asymptotic direction $\xi_*(y)$ of the competition interface out of a vertex $y$.
The geodesic from $y$ to a vertex $v\ge y+e_1+e_2$ passes through $y+e_1$ if $\Lpp_{y+e_1,v}>\Lpp_{y+e_2,v}$, and through $y+e_2$ if $\Lpp_{y+e_1,v}<\Lpp_{y+e_2,v}$. So the competition interface out of $y$ is a function of the weights $\{\w_z:z\in y+\Z^2_{\ge0},\,z\ne y\}$. Consequently,
\begin{equation}\label{eq:ci-meas}
\text{$\xi_*(y)$ is almost surely equal to a $\kS_{\level(y)+1}$-measurable random direction.}
\end{equation}

\begin{proposition}\label{pr:cont}
Assume that $\mu$ has no atoms. Then, almost surely, the following hold for each continuity direction $\xi$.  
\begin{enumerate} [label={\rm(\alph*)}, ref={\rm(\alph*)}] \itemsep=3pt
\item\label{cont:tie} All the ties of $B^\xi(\w)$ are on one antidiagonal: if $B^\xi(\w)$ has a tie at $x$ and a tie at $y$, then $\level(x)=\level(y)$.
\item\label{cont:two} For every $u\in\Z^2$, there are at most two $\Uset_\xi$-directed elements in $\Geo_u^\w$.
\end{enumerate}
\end{proposition}

\begin{proof}
Let $x,y\in\Z^2$ with $\level(x)<\level(y)$. By \eqref{eq:ci-meas}, $\xi_*(y)$ is almost surely equal to a $\kS_{\level(x)+2}$-measurable random direction. So by Lemma~\ref{lem:notie}, almost surely, $B^{\xi_*(y)\pm}(\w)$ has no tie at $x$. Let $\w\in\Omega_1$ be such that this holds for all such pairs $x$ and $y$, and such that the properties of $\xi_*$ in 
Remark~\ref{rk:ci} hold. Let $\xi\in(\ri\Uset)\setminus\jumps^\w$.

\smallskip
\ref{cont:tie} Suppose that $B^\xi(\w)$ has a tie at $y$. Then $\cgeod^{B^\xi(\w),y,e_1}$ and $\cgeod^{B^\xi(\w),y,e_2}$ take different steps from $y$, and both are $\Uset_\xi$-directed geodesics by Theorem~\ref{thm:bus}\ref{bus:geo}. So $\xi=\xi_*(y)$, by Remark~\ref{rk:ci}(\ref{rkci:two}). By the choice of $\w$, $B^\xi(\w)=B^{\xi_*(y)\pm}(\w)$ has no tie at any $x$ with $\level(x)<\level(y)$.

\smallskip
\ref{cont:two} Suppose that there exist three distinct $\Uset_\xi$-directed elements in $\Geo_u^\w$. By Theorem~\ref{thm:bus}\ref{bus:A}, all three are $B^\xi(\w)$-geodesics. Let $x$ be the vertex at which they first fail to take the same step. Then $B^\xi(\w)$ has a tie at $x$. Two of the three take the same step from $x$, and these two separate at a later vertex $y$, where $B^\xi(\w)$ has another tie. Since $\level(x)<\level(y)$, this contradicts part \ref{cont:tie}.
\end{proof}

\subsection{Proofs of Theorem~\ref{thm:two} and Corollary~\ref{cor:dir}}\label{sub:pf-two}

\begin{proof}[Proof of Theorem~\ref{thm:two}]
Let $\Omega_2'\subset\Omega_2$ be an event of full probability on which the conclusions of Lemma~\ref{lem:jump-tie} and Proposition~\ref{pr:cont} hold, and let
$\Omega_3=\bigcap_{z\tsp\in\tsp\Z^2}T_z^{-1}\Omega_2'$.
This is a shift-invariant event of full probability. Let $\w\in\Omega_3$, $\xi\in\ri\Uset$, and $u\in\Z^2$.

\smallskip
\ref{two:tie} The first claim is Lemma~\ref{lem:jump-tie}. A $B$-geodesic has no choice at a vertex at which $B$ has no tie, so a recovering cocycle without ties has exactly one semi-infinite geodesic out of each vertex.

\smallskip
\ref{two:cont} This is Proposition~\ref{pr:cont}\ref{cont:tie}.

\smallskip
\ref{two:two} By Theorem~\ref{thm:bus}\ref{bus:extremal}, $\cgeod^{B^{\xi-}(\w),u,e_2}$ and $\cgeod^{B^{\xi+}(\w),u,e_1}$ are $\Uset_\xi$-directed geodesics out of $u$. Let $\pi$ be a $\Uset_\xi$-directed element of $\Geo_u^\w$. Suppose first that $\xi\in\jumps^\w$. By Theorem~\ref{thm:main}, $\pi$ is a $B^{\xi\sig}(\w)$-geodesic for a sign $\sigg\in\{-,+\}$, and by part \ref{two:tie} it is equal to $\cgeod^{B^{\xi-}(\w),u,e_2}$ or to $\cgeod^{B^{\xi+}(\w),u,e_1}$. Suppose next that $\xi\notin\jumps^\w$. If $\pi$ were different from both $\cgeod^{B^{\xi-}(\w),u,e_2}$ and $\cgeod^{B^{\xi+}(\w),u,e_1}$, then by \eqref{eq:extremal} these two would be different from each other, and there would be three distinct $\Uset_\xi$-directed geodesics out of $u$. This is excluded by Proposition~\ref{pr:cont}\ref{cont:two}.

\smallskip
\ref{two:all} The trivial paths $u+\Z_{\ge0}e_1$ and $u+\Z_{\ge0}e_2$ are geodesics, because each of their finite segments is the only admissible path between its endpoints. By Theorem~\ref{thm:bus}\ref{bus:extremal}, $\cgeod^{B^{\zeta-}(\w),u,e_2}$ and $\cgeod^{B^{\zeta+}(\w),u,e_1}$ are elements of $\Geo_u^\w$ for every $\zeta\in\ri\Uset$. Conversely, by Theorem~\ref{thm:bus}\ref{bus:dir}, every nontrivial element of $\Geo_u^\w$ is $\Uset_\zeta$-directed for some $\zeta\in\ri\Uset$. By part \ref{two:two} with $\zeta$ in place of $\xi$, it is one of these two paths.
\end{proof}

\begin{proof}[Proof of Corollary~\ref{cor:dir}]
Let $\w\in\Omega_3$, $u\in\Z^2$, and $\xi\in\Uset$. If $\xi\in\ri\Uset$, a $\xi$-directed geodesic is $\Uset_\xi$-directed, and the claim is Theorem~\ref{thm:two}\ref{two:two}. Let $\xi=e_i$ with $i\in\{1,2\}$. A nontrivial semi-infinite geodesic is directed into a $g$-face, by Theorem~\ref{thm:bus}\ref{bus:dir}, and the $g$-faces are closed subsets of $\ri\Uset$ by \eqref{eq:face-ends}. So the only $e_i$-directed element of $\Geo_u^\w$ is the half-line $u+\Z_{\ge0}e_i$.
\end{proof}

\appendix

\section{Proofs of inputs}\label{app:inputs}
This appendix derives Lemmas~\ref{lem:crossing} and~\ref{lem:faces} and Theorems~\ref{thm:fixed} and~\ref{thm:bus} from the literature. It is a compilation of material from earlier works, in light of the differentiability of the shape function in Theorem~\ref{thm:diff}, and it is included for completeness. The standing assumptions \ref{A1}--\ref{A3} are in force.

\begin{proof}[Proof of Lemma~\ref{lem:crossing}]
\ref{cross:1} The claim is $\Lpp_{x,v'}+\Lpp_{x+e_1,v}\le\Lpp_{x,v}+\Lpp_{x+e_1,v'}$. Let $\sigma'$ be a geodesic from $x$ to $v'$ and $\sigma$ a geodesic from $x+e_1$ to $v$. On the level of $x+e_1$, $\sigma'$ is weakly to the left of $\sigma$. Since $v\preceq v'$, on the lower of the levels of $v$ and $v'$ it is weakly to the right. By planarity the two paths have a common vertex. Interchanging the two paths after this vertex gives admissible paths from $x$ to $v$ and from $x+e_1$ to $v'$ with the same total weight. Part \ref{cross:2} is proved in the same way, with a geodesic from $x$ to $v$ and a geodesic from $x+e_2$ to $v'$.
\end{proof}

The Busemann process was constructed in \cite{Jan-Ras-Sep-26},  and its relation to geodesics comes from \cite{Geo-Ras-Sep-17-ptrf-1,Geo-Ras-Sep-17-ptrf-2}. Two remarks are in order. First, the lower bound on the weights in \cite{Geo-Ras-Sep-17-ptrf-1,Geo-Ras-Sep-17-ptrf-2} serves only to construct cocycles, which the Busemann process supplies without it, as explained in \cite[Remarks~A.2, A.3, and~A.5]{Jan-Ras-Sep-23} and demonstrated further down. Second, \cite{Geo-Ras-Sep-17-ptrf-1,Geo-Ras-Sep-17-ptrf-2,Jan-Ras-20-aop,Jan-Ras-Sep-23,Gro-Jan-Ras-25-jsp,Jan-Ras-Sep-26} 
rely on the boundary asymptotics of the shape function \cite[Theorem~2.4]{Mar-04} for the following facts: $\nabla g(\xi)\cdot e_{3-i}\to\infty$ and $\nabla g(\xi)\cdot e_i\to\E[\w_0]$ as $\xi\to e_i$, $i\in\{1,2\}$, no linear segment of $g$ reaches $e_1$ or $e_2$, and $g$ has infinitely many $g$-faces.
These asymptotics come from the explicit shape function of an exactly solvable model, the Sepp\"al\"ainen--Johansson model \cite{Sep-98-aop-2,Kur-01}. To remove this last dependence on solvability, we prove the first two facts in the following lemma. The third follows from the first, as shown in the proof of Lemma~\ref{lem:faces}\ref{faces:face}. The fourth follows from the third, because by \eqref{eq:face-ends} each $g$-face is a compact subset of $\ri\Uset$, and $\ri\Uset$ is the union of the $g$-faces.

\begin{lemma}\label{app:steep}
For $i\in\{1,2\}$, $\nabla g(\xi)\cdot e_{3-i}\to\infty$ and $\nabla g(\xi)\cdot e_i\to\E[\w_0]$ as $\xi\to e_i$ in $\ri\Uset$.
\end{lemma}
\begin{proof}
By symmetry let $i=1$. The function $f(t)=g(1,t)$ is concave and continuous on $[0,\infty)$ and differentiable on $(0,\infty)$, and $f(0)=\E[\w_0]$ by \eqref{eq:shape} and the law of large numbers. By homogeneity, $\nabla g(\xi)=\nabla g(1,t)=\bigl(f(t)-tf'(t),f'(t)\bigr)$ for $t=\xi\cdot e_2/\xi\cdot e_1$, and $\xi\to e_1$ if and only if $t\searrow0$. For $0<t\le1$, concavity gives $tf'(1)\le tf'(t)\le f(t)-f(0)$, so the first coordinate tends to $f(0)$ as $t\searrow0$. Concavity also gives $\lim_{t\searrow0}f'(t)\ge m\bigl(f(\tfrac1m)-f(0)\bigr)=g(m,1)-m\,\E[\w_0]$ for every $m\in\N$. It remains to show that the right-hand side tends to infinity with $m$.

For $j\in\Z_{\ge0}$ let $X_j$ and $X_j'$ be the sums of the weights in $\{(jm+i,j):1\le i\le m\}$ and in $\{(jm+i,j+1):0\le i\le m-1\}$. These are the weights collected, after the initial vertex, by the two admissible paths from $(jm,j)$ to $((j+1)m,j+1)$ that take their step $e_2$ last and first. Concatenating the better of the two for $0\le j<n$ gives $\Lpp_{0,(nm,n)}\ge\sum_{j=0}^{n-1}\bigl(\w_{(jm,j)}+X_j\vee X_j'\bigr)$, a sum of i.i.d.\ terms. By \eqref{eq:shape} and the law of large numbers,
\[
g(m,1)\ge\E[\w_0]+\E[X_0\vee X_0']=(m+1)\,\E[\w_0]+\tfrac12\,\E\abs{X_0-X_0'} .
\]
The difference $X_0-X_0'$ has the distribution of the position after $m$ steps of a random walk with i.i.d.\ centered steps, which are not almost surely zero by \ref{A1}. The expected absolute value of this position is nondecreasing in $m$. It is unbounded, because otherwise the walk would be a martingale bounded in $L^1$ and would converge almost surely, which is impossible because its steps are i.i.d.\ and not almost surely zero.
\end{proof}

\begin{proof}[Proof of Lemma~\ref{lem:faces}]
Part \ref{faces:mono} is \cite[Lemma~4.6(a)]{Jan-Ras-20-aop} at zero temperature, with the continuity noted before \eqref{eq:face}.

\smallskip
\ref{faces:face} By concavity and homogeneity, $g(\zeta)\le g(\xi)+\nabla g(\xi)\cdot(\zeta-\xi)=\nabla g(\xi)\cdot\zeta$ for $\zeta\in\R^2_{\ge0}$. If equality holds at $\zeta\in\ri\Uset$, then the nonnegative function $z\mapsto\nabla g(\xi)\cdot z-g(z)$ has a minimum at $\zeta$, so $\nabla g(\zeta)=\nabla g(\xi)$. The converse holds because $g(\zeta)=\nabla g(\zeta)\cdot\zeta$. Equality at $e_1$ would give $g(1,t)-g(1,0)\le t\,\partial_2g(\xi)$ for all $t>0$. This is impossible, because $(g(1,t)-g(1,0))/t\ge\partial_2g(1,t)$ by concavity, and the right-hand side tends to infinity as $t\searrow0$ by Lemma~\ref{app:steep}. By symmetry, equality cannot hold at $e_2$. Thus the set of equality is $\Uset_\xi$. It is convex, closed in $\Uset$, and does not contain $e_1$ or $e_2$, so it is a closed segment with endpoints in $\ri\Uset$. Two $g$-faces are equal or disjoint by definition, and then the last claim follows from part \ref{faces:mono}.
\end{proof}

\begin{proof}[Proof of Theorems~\ref{thm:fixed} and~\ref{thm:bus}] We begin by indexing the Busemann process of \cite[Theorem~3.11]{Jan-Ras-Sep-26} by directions.
By Theorem~\ref{thm:diff}, the only supergradient of $g$ at $\xi\in\ri\Uset$ is $\nabla g(\xi)$. By Lemma~\ref{app:steep}, there is no supergradient at $e_i$, $i\in\{1,2\}$. 
Hence, by \cite[Proposition~3.6 and Remark~3.7(a)]{Jan-Ras-Sep-26}, the index set of the Busemann process $\{B^{\tilt\sig}\}$ of \cite[Theorem~3.11]{Jan-Ras-Sep-26} is $\{\tiltof{\xi}:\xi\in\ri\Uset\}$. As in \cite[Remarks~2.9 and~3.12]{Jan-Ras-Sep-26}, we index this process by directions:
\begin{equation}\label{eq:app-dirindex}
B^{\xi\sig}=B^{\tiltof{\xi}\tspa\sig}\qquad\text{and}\qquad B^\xi=B^{\xi+}\qquad\text{for }\xi\in\ri\Uset\text{ and }\sigg\in\{-,+\}.
\end{equation}

\begin{remark}
This is also the Busemann process of \cite[Theorem~A.1]{Jan-Ras-Sep-23}, in the notation of that paper, realized on $(\Omega,\kS,\P)$ as in \cite[Remark~A.3]{Jan-Ras-Sep-23}. The two descriptions agree almost surely. Indeed, for each fixed $\xi\in\ri\Uset$, the cocycle $B^{\xi\sig}$ of \cite[Theorem~A.1]{Jan-Ras-Sep-23} has coalescing geodesics by \cite[Theorem~A.1]{Geo-Ras-Sep-14} (see also \cite[Theorem~2.11]{Jan-Ras-Sep-26}), and it has the deterministic tilt $\tiltof{\xi}$ by \cite[Lemma~4.5(c)]{Jan-Ras-20-aop}, because $\nabla g(\xi)$ is the only supergradient of $g$ at $\xi$. So it is almost surely equal to $B^\xi(\w)$ by \cite[Theorem~3.15]{Jan-Ras-Sep-26}. Then the one-sided continuity in \cite[Theorem~A.1(g)]{Jan-Ras-Sep-23} and  \cite[Theorem~3.11(e)]{Jan-Ras-Sep-26} together with Lemma~\ref{lem:faces} extends the equality from a countable dense set of directions to all directions.
\end{remark}

With the notation in \eqref{eq:app-dirindex}, \cite[Theorem~3.11 and Remark~3.13]{Jan-Ras-Sep-26} and Lemma~\ref{lem:faces} give parts \ref{bus:coc}--\ref{bus:cont} and the last statement of Theorem~\ref{thm:bus}, and the properties of $B^\xi$ in Theorem~\ref{thm:fixed} other than the limit in \eqref{eq:buslim}.  Parts \ref{bus:coc} and \ref{bus:mono} hold for all directions on one event by the construction in \cite[Section~4.3]{Jan-Ras-Sep-26}, and the statements of part \ref{bus:mono} about the $g$-faces that are not single points hold almost surely because there are at most countably many such $g$-faces, to each of which \cite[Theorem~3.11(a)]{Jan-Ras-Sep-26} applies. Let $\Omega_0$ be a shift-invariant event of full probability on which parts \ref{bus:coc}--\ref{bus:cont} hold, and set $B^{\xi\sig}=0$ off $\Omega_0$. By parts \ref{bus:mono} and \ref{bus:cont}, $B^{\xi+}(\w,x,x+e_i)$ and $B^{\xi-}(\w,x,x+e_i)$ are monotone in $\xi$ and right- and left-continuous, respectively, which gives joint Borel measurability in $(\xi,\w)$, first for the nearest-neighbor increments and then for all increments by the cocycle property.

On $(\Omega,\kS,\P)$ itself, the cocycles $B^\xi_+=B^\xi_-=B^{\xi+}$, $\xi\in\ri\Uset$, have the properties (i)--(v) of \cite[Theorem~5.2]{Geo-Ras-Sep-17-ptrf-1}. They are ergodic because they are shift-covariant functions of the weights, the independence property follows from their forward measurability, and the other properties are those of the previous paragraph, together with Lemma~\ref{lem:faces}\ref{faces:face} for the duality of $\tiltof{\xi}$ and $\xi$ in (ii). Hence the results of \cite[Section~6]{Geo-Ras-Sep-17-ptrf-1} and of \cite{Geo-Ras-Sep-17-ptrf-2} hold for them, with no lower bound on the weights. By Theorem~\ref{thm:diff} all the differentiability hypotheses of those results are satisfied, and by Lemma~\ref{lem:faces}\ref{faces:face} the sets $\Uset_{\xi\pm}$ of those papers are the $g$-faces $\Uset_\xi$.

We now finish the proof of Theorem~\ref{thm:fixed}. Fix $\xi\in\ri\Uset$. The properties of $B^\xi$ in Theorem~\ref{thm:fixed} other than the limit in \eqref{eq:buslim} were verified above, the ones for a fixed $\w$ on the event $\Omega_0$. By \cite[Corollary~6.2]{Geo-Ras-Sep-17-ptrf-1}, the limit in \eqref{eq:buslim} holds on an event of full probability. Let $E\subset\Omega_0$ be an event of full probability on which \eqref{eq:buslim} holds and $B^{\xi-}=B^{\xi+}$, the latter by the already proven last statement of Theorem~\ref{thm:bus}. Then $\Omega_\xi=\bigcap_{z\tsp\in\tsp\Z^2}T_z^{-1}E$ is a shift-invariant event of full probability on which \eqref{eq:buslim} holds. Since $\Omega_\xi\subset\Omega_0$, the properties of $B^\xi(\w)$ for a fixed $\w$ hold for every $\w\in\Omega_\xi$. This proves Theorem~\ref{thm:fixed}.\smallskip

Finally, we complete the proof of Theorem \ref{thm:bus}. Parts \ref{bus:coc}--\ref{bus:cont} and the last statement were verified above, on the event $\Omega_0$. Let $\Uz$ be a countable dense subset of $\ri\Uset$. Let $\Omega_1$ be the intersection of the images under all the shifts of the intersection of $\Omega_0$, the events $\Omega_\zeta$ for $\zeta\in\Uz$, and the events of full probability of the results cited below. Let $\w\in\Omega_1$.

\smallskip
\ref{bus:axes} For $x=0$ and $\sigg=+$ this is \cite[Lemma~5.1]{Geo-Ras-Sep-17-ptrf-2}, in whose proof Lemma~\ref{app:steep} replaces \cite[Lemma~4.1]{Geo-Ras-Sep-17-ptrf-1}. The limits extend to all $x$ by part \ref{bus:coc} and to $\sigg=-$ by part \ref{bus:mono}.

\smallskip
\ref{bus:dir} By \cite[Theorem~2.1(i)]{Geo-Ras-Sep-17-ptrf-2}, a semi-infinite geodesic $\pi$ is $\Uset_\xi$-directed for some $\xi\in\ri\Uset$ or satisfies $\pi_n/n\to e_i$ for some $i\in\{1,2\}$. In the second case it is trivial, by \cite[Lemma~5.1]{Gro-Jan-Ras-25-jsp}, in whose proof part \ref{bus:axes} and \eqref{eq:face-ends} replace the uses of \cite{Mar-04}.

\smallskip
\ref{bus:geo} We use two facts about $\w$-recovering cocycles $B\preceq B'$. First, $\cgeod^{B,u,e_i}\preceq\cgeod^{B',u,e_i}$ for both $i\in\{1,2\}$. By planarity it suffices to exclude that these two paths take the steps $e_1$ and $e_2$, respectively, from a common vertex $x$. If they did, then $\w_x\le B'(x,x+e_1)\le B(x,x+e_1)=\w_x$ and $\w_x\le B(x,x+e_2)\le B'(x,x+e_2)=\w_x$ by \eqref{eq:recovery} and \eqref{eq:order-B}. So both cocycles would have a tie at $x$, and both paths would take the step $e_i$ from $x$. Second, every $B$-geodesic out of $u$ lies between $\cgeod^{B,u,e_2}$ and $\cgeod^{B,u,e_1}$, because by \eqref{eq:tiebreak-t} the path $\cgeod^{B,u,e_i}$ takes the step $e_i$ from every vertex from which some $B$-geodesic takes it.
By the second fact it is enough to consider $\gamma=\cgeod^{B^{\xi\sig}(\w),u,e_i}$. For $\sigg=+$ this is \cite[Theorem~4.3]{Geo-Ras-Sep-17-ptrf-2}. 
The case $\sigg=-$ comes by reflection.
\smallskip
\ref{bus:A} Both coordinates of $\pi_n$ tend to infinity, so the limit in \eqref{eq:Api} exists and is an $\w$-recovering cocycle by \cite[Theorem~B.1]{Jan-Ras-Sep-26}, and $\pi$ is an $\Busgeo_\pi$-geodesic because $\Lpp_{\pi_m,\pi_n}-\Lpp_{\pi_{m+1},\pi_n}=\w_{\pi_m}$ for $n>m$. Let $\zeta,\eta\in\Uz$ be such that $\overline\zeta\prec\underline\xi$ and $\overline\xi\prec\underline\eta$, and let $\gamma=\cgeod^{B^\zeta(\w),u,e_1}$ and $\gamma'=\cgeod^{B^\eta(\w),u,e_1}$ for some $u\in\Z^2$. By part \ref{bus:geo}, $\gamma_n\preceq\pi_n\preceq\gamma'_n$ for large $n$, and then $\Busgeo_\gamma\preceq\Busgeo_\pi\preceq\Busgeo_{\gamma'}$ by \cite[Lemma~B.3]{Jan-Ras-Sep-26}. By \eqref{eq:buslim}, $\Busgeo_\gamma=B^\zeta(\w)$ and $\Busgeo_{\gamma'}=B^\eta(\w)$. Letting $\zeta\to\underline\xi$ and $\eta\to\overline\xi$ along $\Uz$ gives \eqref{eq:sandwich}, by part \ref{bus:cont}. The last claim follows from \eqref{eq:sandwich} and the cocycle property.

\smallskip
\ref{bus:extremal} The two paths are $\Uset_\xi$-directed by part \ref{bus:geo}. By part \ref{bus:A} and the two facts at the beginning of the proof of part \ref{bus:geo},
$\cgeod^{B^{\xi-}(\w),u,e_2}\preceq\cgeod^{\Busgeo_\pi,u,e_2}\preceq\pi\preceq\cgeod^{\Busgeo_\pi,u,e_1}\preceq\cgeod^{B^{\xi+}(\w),u,e_1}.$
\end{proof}

\small

\bibliographystyle{aop-no-url}
\bibliography{masterbib}

\begin{thebibliography}{32}
\expandafter\ifx\csname natexlab\endcsname\relax\def\natexlab#1{#1}\fi
\expandafter\ifx\csname url\endcsname\relax
  \def\url#1{\texttt{#1}}\fi
\expandafter\ifx\csname urlprefix\endcsname\relax\def\urlprefix{URL }\fi

\bibitem{Ahl-Hof-16-}
\textsc{Ahlberg, D.} and \textsc{Hoffman, C.} (2016).
\newblock Random coalescing geodesics in first-passage percolation. Preprint (\href{https://arxiv.org/abs/1609.02447}{\tt arXiv:1609.02447}).

\bibitem{Ami-Ang-Val-11}
\textsc{Amir, G.}, \textsc{Angel, O.} and \textsc{Valk\'o, B.} (2011).
\newblock The {TASEP} speed process.
\newblock \textit{Ann. Probab.} \textbf{39} 1205--1242.

\bibitem{Arm-Bou-26-}
\textsc{Armstrong, S.} and \textsc{Bou-Rabee, A.} (2026).
\newblock Geodesics and the limit shape in planar first-passage percolation.
\newblock Preprint, available at \href{https://github.com/nitromannitol/FPP-Geodesics/blob/main/papers/simplified/Combined/paper.pdf}{GitHub}.

\bibitem{Bur-Kea-89}
\textsc{Burton, R.~M.} and \textsc{Keane, M.} (1989).
\newblock Density and uniqueness in percolation.
\newblock \textit{Comm. Math. Phys.} \textbf{121} 501--505.

\bibitem{Bus-25-}
\textsc{Busani, O.} (2025).
\newblock Non-existence of three non-coalescing infinite geodesics with the same direction in the directed landscape.
\newblock \textit{Probab. Th. Rel. Fields} \href{https://doi.org/10.1007/s00440-025-01451-z}{\tt Online first}.

\bibitem{Bus-55}
\textsc{Busemann, H.} (1955).
\newblock \textit{The geometry of geodesics}.
\newblock Academic Press, Inc., New York, N.Y.

\bibitem{Cat-Pim-11}
\textsc{Cator, E.} and \textsc{Pimentel, L. P.~R.} (2011).
\newblock A shape theorem and semi-infinite geodesics for the {H}ammersley model with random weights.
\newblock \textit{ALEA Lat. Am. J. Probab. Math. Stat.} \textbf{8} 163--175.

\bibitem{Cat-Pim-12}
\textsc{Cator, E.} and \textsc{Pimentel, L. P.~R.} (2012).
\newblock Busemann functions and equilibrium measures in last passage percolation models.
\newblock \textit{Probab. Theory Related Fields} \textbf{154} 89--125.

\bibitem{Cou-11}
\textsc{Coupier, D.} (2011).
\newblock Multiple geodesics with the same direction.
\newblock \textit{Electron. Commun. Probab.} \textbf{16} 517--527.

\bibitem{Cou-Hei-12}
\textsc{Coupier, D.} and \textsc{Heinrich, P.} (2012).
\newblock Coexistence probability in the last passage percolation model is $6-8\log 2$.
\newblock \textit{Ann. Inst. Henri Poincar\'e Probab. Stat.} \textbf{48} 973--988.

\bibitem{Fan-Sep-20}
\textsc{Fan, W.-T.~L.} and \textsc{Sepp\"al\"ainen, T.} (2020).
\newblock Joint distribution of {B}usemann functions in the exactly solvable corner growth model.
\newblock \textit{Prob. Math. Phys.} \textbf{1} 55--100.

\bibitem{Fer-Pim-05}
\textsc{Ferrari, P.~A.} and \textsc{Pimentel, L. P.~R.} (2005).
\newblock Competition interfaces and second class particles.
\newblock \textit{Ann. Probab.} \textbf{33} 1235--1254.

\bibitem{Geo-Ras-Sep-17-ptrf-2}
\textsc{Georgiou, N.}, \textsc{Rassoul-Agha, F.} and \textsc{Sepp{\"a}l{\"a}inen, T.} (2017{\natexlab{a}}).
\newblock Geodesics and the competition interface for the corner growth model.
\newblock \textit{Probab. Theory Related Fields} \textbf{169} 223--255.

\bibitem{Geo-Ras-Sep-17-ptrf-1}
\textsc{Georgiou, N.}, \textsc{Rassoul-Agha, F.} and \textsc{Sepp{\"a}l{\"a}inen, T.} (2017{\natexlab{b}}).
\newblock Stationary cocycles and {B}usemann functions for the corner growth model.
\newblock \textit{Probab. Theory Related Fields} \textbf{169} 177--222.

\bibitem{Geo-Ras-Sep-14}
\textsc{Georgiou, N.}, \textsc{Rassoul-Agha, F.} and \textsc{Sepp\"al\"ainen, T.} (2026).
\newblock Geodesics and the competition interface for the corner growth model. Extended version (\href{https://arxiv.org/abs/1510.00860v3}{\tt arXiv 1510.00860v3}).

\bibitem{Gro-Jan-Ras-25-jsp}
\textsc{Groathouse, S.}, \textsc{Janjigian, C.} and \textsc{Rassoul-Agha, F.} (2025).
\newblock Non-existence of non-trivial bi-infinite geodesics in {G}eometric {L}ast {P}assage {P}ercolation.
\newblock \textit{J. Stat. Phys.} \textbf{192} Paper No. 81.

\bibitem{Hof-05}
\textsc{Hoffman, C.} (2005).
\newblock Coexistence for {R}ichardson type competing spatial growth models.
\newblock \textit{Ann. Appl. Probab.} \textbf{15} 739--747.

\bibitem{Hof-08}
\textsc{Hoffman, C.} (2008).
\newblock Geodesics in first passage percolation.
\newblock \textit{Ann. Appl. Probab.} \textbf{18} 1944--1969.

\bibitem{How-New-97}
\textsc{Howard, C.~D.} and \textsc{Newman, C.~M.} (1997).
\newblock Euclidean models of first-passage percolation.
\newblock \textit{Probab. Theory Related Fields} \textbf{108} 153--170.

\bibitem{Jan-Ras-20-aop}
\textsc{Janjigian, C.} and \textsc{Rassoul-Agha, F.} (2020).
\newblock Busemann functions and {G}ibbs measures in directed polymer models on {$\mathbb Z^2$}.
\newblock \textit{Ann. Probab.} \textbf{48} 778--816.

\bibitem{Jan-Ras-Sep-23}
\textsc{Janjigian, C.}, \textsc{Rassoul-Agha, F.} and \textsc{Sepp\"{a}l\"{a}inen, T.} (2023).
\newblock Geometry of geodesics through {B}usemann measures in directed last-passage percolation.
\newblock \textit{J. Eur. Math. Soc. (JEMS)} \textbf{25} 2573--2639.

\bibitem{Jan-Ras-Sep-26-bus-}
\textsc{Janjigian, C.}, \textsc{Rassoul-Agha, F.} and \textsc{Sepp\"al\"ainen, T.} (2026{\natexlab{a}}).
\newblock Busemann functions, geodesics, and eternal solutions in the planar corner growth model.
\newblock Forthcoming.

\bibitem{Jan-Ras-Sep-26-diff-}
\textsc{Janjigian, C.}, \textsc{Rassoul-Agha, F.} and \textsc{Sepp\"al\"ainen, T.} (2026{\natexlab{b}}).
\newblock Differentiability of the shape function in the planar corner growth model.
\newblock Preprint (\href{https://arxiv.org/abs/2611.33433}{\tt arXiv:2611.33433}).

\bibitem{Jan-Ras-Sep-26}
\textsc{Janjigian, C.}, \textsc{Rassoul-Agha, F.} and \textsc{Sepp\"al\"ainen, T.} (2026{\natexlab{c}}).
\newblock Strong existence and uniqueness of the tilt-indexed {B}usemann process in the planar corner growth model.
\newblock \textit{Electron. J. Probab.} \textbf{31} 1--35.

\bibitem{Kur-01}
\textsc{Johansson, K.} (2001).
\newblock Discrete orthogonal polynomial ensembles and the {P}lancherel measure.
\newblock \textit{Ann. of Math. (2)} \textbf{153} 259--296.

\bibitem{Lic-New-96}
\textsc{Licea, C.} and \textsc{Newman, C.~M.} (1996).
\newblock Geodesics in two-dimensional first-passage percolation.
\newblock \textit{Ann. Probab.} \textbf{24} 399--410.

\bibitem{Mar-04}
\textsc{Martin, J.~B.} (2004).
\newblock Limiting shape for directed percolation models.
\newblock \textit{Ann. Probab.} \textbf{32} 2908--2937.

\bibitem{New-95}
\textsc{Newman, C.~M.} (1995).
\newblock A surface view of first-passage percolation.
\newblock In \textit{Proceedings of the {I}nternational {C}ongress of {M}athematicians, {V}ol.\ 1, 2 ({Z}{\"u}rich, 1994)}. Birkh{\"a}user, Basel.

\bibitem{Ope-26-convdiff}
\textsc{{OpenAI}} (2026).
\newblock Strict convexity and differentiability of the planar exponential first-passage limit shape.
\newblock Preprint, available at \href{https://github.com/openai/math/blob/main/preprints/Strict-convexity-and-differentiability-of-the-planar-exponential-first-passage-limit-shape-September-24-2026/main.pdf}{GitHub}.

\bibitem{Ras-Sep-26-concave-}
\textsc{Rassoul-Agha, F.} and \textsc{Sepp\"al\"ainen, T.} (2026).
\newblock Strict concavity of the shape function in the planar corner growth model.
\newblock Forthcoming.

\bibitem{Roc-70}
\textsc{Rockafellar, R.~T.} (1970).
\newblock \textit{Convex analysis}.
\newblock Princeton Mathematical Series, No. 28, Princeton University Press, Princeton, N.J.

\bibitem{Sep-98-aop-2}
\textsc{Sepp{{\"a}}l{{\"a}}inen, T.} (1998).
\newblock Exact limiting shape for a simplified model of first-passage percolation on the plane.
\newblock \textit{Ann. Probab.} \textbf{26} 1232--1250.

\end{thebibliography}

\end{document}